\documentclass[11pt]{article}
\usepackage[hmargin=1in,vmargin=0.98in]{geometry}
\usepackage{amsmath,amssymb,amsthm,booktabs,array}
\usepackage[colorlinks=true,linkcolor=blue,citecolor=blue]{hyperref}
\newtheorem{theorem}{Theorem}[section]
\newtheorem{lemma}[theorem]{Lemma}
\newtheorem{corollary}[theorem]{Corollary}
\newtheorem{proposition}[theorem]{Proposition}
\theoremstyle{remark}
\newtheorem{remark}[theorem]{Remark}
\newcommand{\Z}{\mathbb Z}
\newcommand{\odd}{\mathcal O}
\newcommand{\fl}[1]{\lfloor #1\rfloor}
\newcommand{\ce}[1]{\lceil #1\rceil}

\newcommand{\wt}{\omega}
\newcommand{\Y}{Y_{k,n}}
\title{Odd prime labelings of Cartesian products\\and a proof of the Carter--Fox conjecture on stacked prisms}
\hypersetup{pdftitle={Odd prime labelings of Cartesian products and a proof of the Carter--Fox conjecture on stacked prisms},pdfauthor={Qi Chen, Kevin Douglas Cole Jr., Yuan Li, Curtis Velto Mackey Jr., Malaysia Areyon Reed, Via Anne Weber}}
\author{Qi Chen, Kevin Douglas Cole Jr., Yuan Li$^{*}$,\\
Curtis Velto Mackey Jr., Malaysia Areyon Reed and Via Anne Weber\\[5pt]
\small Department of Mathematics, Winston-Salem State University\\
\small Winston-Salem, NC 27110, USA\\[3pt]
\small $^{*}$Corresponding author, Yuan Li \quad \texttt{liyu@wssu.edu}\\
\footnotesize\texttt{chenqi@wssu.edu, kcole123@rams.wssu.edu}\\
\footnotesize\texttt{cmackey123@rams.wssu.edu, mreed123@rams.wssu.edu, sweber124@rams.wssu.edu}}
\date{}
\begin{document}
\maketitle
\begin{abstract}
An odd prime labeling of a graph of order $N$ assigns the first $N$ positive odd integers bijectively to its vertices so that adjacent labels are coprime. We prove the Carter--Fox conjecture that every stacked prism $C_k\square P_n$ is odd prime for $k\ge3$ and $n\ge1$. The proof combines residue classes, a two-stage matching argument and finite computer certificates. For Cartesian products of paths and cycles, a dyadic ordering of Zhang and Li gives explicit labelings when all but at most one factor have power-of-two order. This includes all hypercubes. We also label folded and incomplete hypercubes. With arbitrary side lengths only finitely many products can fail to be odd prime, although our sufficient order threshold $\exp(\exp(54.4))$ is beyond computation. For bipartite $F$, put $x=\log n$. If $x\ge1024$, then $F\square C_n$ is odd prime whenever $|V(F)|\le n^D$ and $\Delta(F)+2\le D$, with $D=n^{1/7}/(2x^3)$. For all sufficiently large $n$ we may take $D=n^{10/39}/x^{40/39}$. An explicit biclique bound shows that $K_{a,a}\square C_n$ fails to be odd prime for $n\ge3$ and $2an>e^{64n^2}$. These examples violate both bounds on $F$, leaving open whether the order bound alone suffices.
\end{abstract}



\section{Introduction}
A graph of order $N$ is \emph{odd prime} if its vertices admit a bijection to $\odd_N=\{2j+1:0\le j<N\}$ with adjacent labels coprime. This is the odd analogue of a prime labeling, which uses the labels $1,\dots,N$. Prajapati and Shah~\cite[Conjecture 2.14]{PS18} conjectured that every prime graph is odd prime. Youssef and Almoreed~\cite[Conjecture 1]{YA} and Carter and Fox~\cite[Conjecture 25]{CF} also stated this conjecture. See Gallian~\cite{Gallian} for background and~\cite{PS18,YA,SS21,SEA} for odd prime labelings. We use finite simple graphs, Cartesian products $\square$, paths $P_n$ ($n\ge1$) and cycles $C_k$ ($k\ge3$), and natural logarithms.

We ask which Cartesian products are odd prime. Binary indexing handles hypercubes directly. In a stacked prism the labeling must respect both the closing edges of every cycle and the edges between successive layers. Our proof handles all widths and heights. For general products we obtain sufficient conditions on the side lengths or on the total order.

\subsection{Results}
Carter and Fox~\cite[Conjecture 13]{CF} conjectured that every stacked prism is odd prime. Write $\Y=C_k\square P_n$, where positions in a layer are indexed cyclically modulo $k$ and successive layers are joined at equal positions.
\begin{theorem}\label{main}
For every $k\ge3$ and $n\ge1$ the graph $\Y$ is odd prime.
\end{theorem}
Deleting closing edges gives all planar grids with a side of length at least three. The remaining grids are paths and $C_4$.

The next result has no size restriction and an elementary proof. Let $Q_2^n$ be the hypercube, with vertex set $\{0,1\}^n$ and an edge between two vertices when they differ in exactly one coordinate. It is the product of $n$ copies of $P_2$.
\begin{theorem}\label{cube}
For every $n\ge1$ the hypercube $Q_2^n$ is odd prime. The following graphs are also odd prime:
\begin{enumerate}
\item[(a)] every Cartesian product of finitely many paths and cycles in which all factors but at most one have order a power of two;
\item[(b)] the folded hypercube, obtained from $Q_2^n$ by joining each vertex to its complement;
\item[(c)] the incomplete hypercube of order $N$, for every $N\ge1$. This is the graph on $\{0,\dots,N-1\}$ in which two integers are adjacent when their binary expansions differ in exactly one digit.
\end{enumerate}
\end{theorem}
Part~(a), and with it the statement for $Q_2^n$, follows from orderings constructed by Zhang and Li~\cite[Theorem 22.9]{ZL}. We include a direct proof in Section~\ref{sec:dyadic}. It uses no sieve estimate, matching theorem or computation. Folded and incomplete hypercubes were studied as interconnection networks in~\cite{EAL} and~\cite{Katseff}, respectively.

The dyadic argument need not work when two side lengths are not powers of two. Our third result treats all products of paths and cycles at once, with any number of factors and including those with odd cycles as factors, at the cost of a lower bound on the order.
\begin{theorem}\label{thm:explicit}
Let $G$ be a Cartesian product of finitely many factors, each a path or a cycle. If $G$ has order at least $R_0=\exp(\exp(54.4))$, then $G$ is odd prime.
\end{theorem}
Here $R_0<10^{10^{23.3}}$. In particular, only finitely many products of paths and cycles can fail to be odd prime, and $C_3^{\square d}$ is odd prime for all large $d$. Theorem~\ref{thm:explicit} needs no dyadic structure, and it also proves Theorem~\ref{main} whenever $kn\ge R_0$. Its threshold is far beyond computation, however. For hypercubes it would require $n>6\cdot10^{23}$, whereas Theorem~\ref{cube} covers every $n$. For prisms of arbitrary width we know no comparably simple ordering, so Theorem~\ref{main} needs a separate argument with explicit and computable ranges.

The fourth result allows a general bipartite base graph and a cyclic time direction.
\begin{theorem}\label{bip}
Let $x=\log n\ge1024$ and $D=n^{1/7}/(2x^3)$.
\begin{enumerate}
\item[(a)] Let $F$ be a bipartite graph with a chosen bipartition and vertices numbered $0,\dots,m-1$, where $m\le n^D$ and $\Delta(F)+2\le D$. Put one copy of $F$ at each $t\in\Z/n\Z$. Join $(i,t)$ to $(i,t+1)$ for $0\le t<n-1$, and $(i,n-1)$ to $(\pi(i),0)$ for a permutation $\pi$ preserving the two sides. The resulting graph is odd prime. Moreover, the labels on each row $\{(i,t):0\le t<n\}$ can be required to be exactly $\{2j+1:in\le j<(i+1)n\}$.
\item[(b)] Let $V=A\sqcup B$ with $|V|=m\le n^D$. Let $G$ be a graph on $V\times\Z/n\Z$ whose edges join $A$ to $B$ within a layer, or join vertices of the same side in consecutive layers. If $4\max(1,\Delta(G))\le D$, then $G$ is odd prime.
\item[(c)] For all sufficiently large $n$, parts~(a) and~(b) hold with $D=n^{10/39}/x^{40/39}$.
\end{enumerate}
\end{theorem}
With $\pi$ the identity, part~(a) is the statement that $F\square C_n$ is odd prime. The twist need not preserve the edges of $F$. Examples include the nonplanar $K_{3,3}\square C_n$ and the tori $C_{2r}\square C_n$ for $r\ge2$. Part~(b) allows the layers to vary and many neighbours in adjacent layers. Part~(c) raises the exponent of $n$ in the degree scale from $1/7$ to $10/39$, asymptotically. Remark~\ref{rem:range} quantifies how slowly the Hall estimate in this proof becomes useful. For products of paths and cycles we obtain the following.

\begin{corollary}\label{boxes}
Let $G$ be a Cartesian product of $d\ge2$ paths and cycles with longest side $n$. Suppose that every factor other than one longest factor is bipartite. Then $G$ is odd prime if $\log n\ge\max\{1024,9\log(2d)\}$, and also, for all sufficiently large $d$ (see Remark~\ref{rem:range}), if $n\ge(2d)^{39/10}(4\log(2d))^4$.
\end{corollary}
For $d$ so large that $(2d)^9>e^{1024}$ and Theorem~\ref{bip}(c) applies, the second criterion lowers the sufficient side length from $(2d)^9$ to $(2d)^{39/10}(4\log(2d))^4$.

Unrestricted bipartite bases can fail because of large complete bipartite subgraphs. Zhang and Li~\cite[Theorem 4.7]{ZL} showed that, for all sufficiently large $N$, the coprimality graph of $N$ consecutive integers contains $K_{a,b}$ only if $ab\le CN^2/\log N$, and that this order is attained; for uniformly prime graphs this bounds the size of complete bipartite subgraphs~\cite[Corollary 24.4]{ZL}. Since the odd labels lie in $[1,2N]$, their result implies the following up to the constant. We give a short large-sieve proof with an explicit constant for every $N\ge2$.
\begin{proposition}\label{prop:biclique}
Let $G$ be an odd prime graph of order $N\ge2$. If $G$ contains $K_{a,b}$ as a subgraph, not necessarily induced, then $ab\le16N^2/\log N$.
\end{proposition}
\begin{corollary}\label{cor:biclique}
Let $a,n\ge1$ and let $P$ be $C_n$ $(n\ge3)$ or $P_n$. If $2an>\exp(64n^2)$, then $K_{a,a}\square P$ is not odd prime.
\end{corollary}
By Theorem~\ref{bip}(a) with $F=K_{a,a}$, the graph $K_{a,a}\square C_n$ is odd prime when $\log n\ge1024$ and $a+2\le n^{1/7}/(2(\log n)^3)$; by part~(c) the exponent $1/7$ improves to $10/39$ for extremely large $n$. By Corollary~\ref{cor:biclique} it is not odd prime when $a>e^{64n^2}/(2n)$. These counterexamples violate the order bound $m\le n^D$ of Theorem~\ref{bip} as well as its degree bound, since $m=2a$ far exceeds $n^D$. They therefore show that some restriction on the base graph is needed, but not that the degree bound is needed once the order bound is kept. We return to this question, and to the range of $a$ left open, in Section~\ref{sec:conclusion}.

\subsection{Earlier results}\label{sec:earlier}
Carter and Fox~\cite[Theorems 8--12 and Corollary 14]{CF} settled two layers and the widths $3,5,6$ and $2^a$, with corresponding grid results. They proposed matching consecutive odd blocks by power-of-two differences. Our manuscript~\cite[Section 4]{Chen}, under consideration at \emph{Ars Combinatoria}, carries out this matching for arbitrary block size. Together these works cover $3\le k\le21$ and $k=3\cdot2^a,5\cdot2^a$. Theorem~\ref{main} subsumes the prism and grid existence results of~\cite{CF} and~\cite{Chen}. The periodic constructions, the matching between consecutive blocks and the results on cycle snakes in~\cite{Chen} are not covered here, and the present proofs do not use them.

Power-of-two differences are also the basis of Theorem~\ref{cube}. Zhang and Li~\cite[Theorem 22.9]{ZL} order the vertices of Cartesian products so that adjacent vertices have power-of-two index differences. Their argument for paths and cycles is recalled in Section~\ref{sec:dyadic}. Uniform primality alone does not justify the affine transformation $j\mapsto2j+1$; the power-of-two differences do. Two related notions differ from ours: minimum coprime labeling~\cite{AF} allows labels outside $\odd_N$, and total prime labeling~\cite{FS} also labels edges.

\subsection{Relation to arithmetic matching}
Unlike interval matchings~\cite{BP,P,PS}, a prism site can impose four simultaneous coprimality tests. A particularly close precedent is Serraj's proof that every planar grid admits a prime labeling~\cite[Sections 2 and 5]{Serraj}, which settles the conjecture of Sundaram, Ponraj and Somasundaram~\cite{SPS}. Serraj assigns the even labels to one colour class and controls Hall expansion for the odd labels by bounds on reciprocal-prime weights within divisibility classes. A two-pass matching argument is common to his proof and ours. For odd labelings there are no even labels to fill a colour class, so we select pools by residue classes of indices. Serraj uses strips, individual prime masks and a product flow; our masks are taken over intervals of primes rather than individual primes.

The closest methodological precedent for Sections~\ref{sec:explicit} and~\ref{sec:thm9} is Ho's preprint~\cite[Section 4]{Ho}, which reports a proof that every tree is prime. Ho assigns to each label its type, the set of small primes dividing it, groups primes into blocks to reduce the number of types, compares type counts with the independent Bernoulli$(1/p)$ law by inclusion--exclusion, uses disjoint block types as a sufficient compatibility condition, and proves type-restricted Hall criteria. Our prime intervals, masks, transfer lemmas, disjoint permissions and Hall step follow the same pattern. What is new here is how disjoint permissions are produced on product graphs: by level bands with three colours, which allow odd cycles (Section~\ref{sec:explicit}), and by a common residue walk and complementary permissions within time blocks (Section~\ref{sec:thm9}).

Zhang and Li~\cite[Section 24.4]{ZL} use the same device for uniformly prime graphs. They partition the small odd primes greedily into groups of nearly equal weight~\cite[Lemma 24.9]{ZL}, record for each label the set of groups containing one of its prime divisors, compare these grouped patterns with the product model $\nu(S)=\prod_{i\in S}q_i\prod_{i\notin S}(1-q_i)$, join labels whose patterns are disjoint, and treat exceptional patterns by Hall's theorem~\cite[Lemmas 24.10 and 24.11]{ZL}. Our Lemma~\ref{lem:k} is a variant of their partition lemma, and our masks are their grouped patterns. The corresponding author is a coauthor of~\cite{ZL}. The results of~\cite[Section 24.4]{ZL} construct particular dense uniformly prime bipartite graphs; they do not label prescribed graphs, such as Cartesian products or graphs of bounded degree, which is the setting of Sections~\ref{sec:explicit} and~\ref{sec:thm9}.

Partial assignment before Hall completion also appears in~\cite{HPT,Ho}; Ho~\cite[Corollary 4.4.9, Lemma 4.5.8 and Theorem 8.1.2]{Ho} controls empty rectangles by ranked costs, type restrictions and compatible reserves. In Theorem~\ref{abstract}, placing $b$ heavy labels first forces a Hall obstruction of size $s$ to account for $b+s$ heavy labels in the original pool. Chen and Li~\cite[Lemma 3.1]{CLtrees} use a related rank condition for trees, bounding conflicts by degree layers. Here Theorem~\ref{abstract} treats multiple pools and preplaced labels. Sah and Sawhney~\cite{SS} separate small and large primes in counting coprime permutations.

Serraj's preprint~\cite{Serraj} appeared on 4 December 2026. Our first preprint~\cite{ours}, dated 20 December 2026, already contained Theorem~\ref{main} and the shifted count of Theorem~\ref{abstract}. The present paper supersedes it and substantially increases the allowable order and degree in Theorem~\ref{bip}. Our proofs are self-contained. For prisms the key steps are the residue construction, the shifted count and the certified treatment of the finite ranges.

\subsection{Organization}
Sections~\ref{sec:dyadic} and~\ref{sec:explicit} prove Theorems~\ref{cube} and~\ref{thm:explicit}. Section~\ref{sec:thm9} proves Theorem~\ref{bip} and Corollary~\ref{boxes}, and Section~\ref{sec:lower} gives the biclique obstruction. Sections~\ref{matching}--\ref{rectangle} prove Theorem~\ref{main}. After the matching criterion and prism geometry, we treat the analytic tail, prime-factor budget, progression ranges and remaining rectangle. Cutoffs and size parameters are local to each section.

\section{Dyadic orderings and hypercubes}\label{sec:dyadic}

We prove Theorem~\ref{cube}. The idea is to index the vertices by $0,\dots,N-1$ so that the labels $2j+1$ at the ends of each edge have a difference or a sum that is a power of two.

\begin{lemma}[Dyadic criterion]\label{lem:dyadic}
Let $G$ be a graph of order $N$ and let $\lambda:V(G)\to\{0,\dots,N-1\}$ be a bijection. Suppose that for every edge $uv$ at least one of
\[
 |\lambda(u)-\lambda(v)|\qquad\text{and}\qquad \lambda(u)+\lambda(v)+1
\]
is a power of two, where $1=2^0$ is allowed. Then $f=2\lambda+1$ is an odd prime labeling of $G$.
\end{lemma}
\begin{proof}
The map $f$ is a bijection onto $\{1,3,\dots,2N-1\}$. Let $uv$ be an edge and let $g=\gcd(f(u),f(v))$. Then $g$ divides both
\[
 |f(u)-f(v)|=2|\lambda(u)-\lambda(v)|\qquad\text{and}\qquad f(u)+f(v)=2(\lambda(u)+\lambda(v)+1).
\]
One of these numbers is a power of two, so $g$ is a power of two. Since $g$ divides the odd number $f(u)$, it is odd. Hence $g=1$.
\end{proof}

\begin{proof}[Proof of Theorem~\ref{cube}]
\emph{The hypercube.} For $v=(v_1,\dots,v_n)\in\{0,1\}^n$ put $\lambda(v)=\sum_{i=1}^n2^{i-1}v_i$. By uniqueness of binary expansions, $\lambda$ is a bijection onto $\{0,\dots,2^n-1\}$. If $u$ and $v$ differ only in coordinate $i$, then $|\lambda(u)-\lambda(v)|=2^{i-1}$. Lemma~\ref{lem:dyadic} applies.

\emph{Part (a).} This is the argument of Zhang and Li~\cite[proof of Theorem 22.9]{ZL} for paths and cycles. Index a path consecutively. Index a cycle of order $L$ so that, read around the cycle, the indices are the even numbers below $L$ in increasing order followed by the odd numbers below $L$ in decreasing order; that is, position $p$ receives $2p$ for $p<L/2$ and $2(L-p)-1$ otherwise. Every edge, including the closing edge, then has index difference $1$ or $2$. Let the factors have orders $n_1,\dots,n_d$, ordered so that $n_1,\dots,n_{d-1}$ are powers of two, and let $\lambda_i$ be the indexing of factor $i$. The mixed-radix map
\[
 \lambda(v)=\sum_{i=1}^d\lambda_i(v_i)\prod_{j<i}n_j
\]
is a bijection onto $\{0,\dots,\prod_in_i-1\}$. An edge in coordinate $i$ has index difference $|\lambda_i(v_i)-\lambda_i(w_i)|\prod_{j<i}n_j$. The first factor is $1$ or $2$ and the product is a power of two, so Lemma~\ref{lem:dyadic} applies.

\emph{Part (b).} Use the map $\lambda$ of the hypercube. The complement $\bar v$ of $v$ satisfies $\lambda(v)+\lambda(\bar v)=\sum_{i=1}^n2^{i-1}=2^n-1$. Thus $\lambda(v)+\lambda(\bar v)+1=2^n$ on every added edge, and Lemma~\ref{lem:dyadic} applies.

\emph{Part (c).} Take $\lambda$ to be the identity on $\{0,\dots,N-1\}$. Adjacent integers differ by a power of two, so Lemma~\ref{lem:dyadic} applies.
\end{proof}

\paragraph{Example.}
In $Q_2^3$ the vertices $v_1v_2v_3$, taken in the order
\[
 000,\ 100,\ 010,\ 110,\ 001,\ 101,\ 011,\ 111,
\]
receive the labels $1,3,5,7,9,11,13,15$. Every edge has label difference $2$, $4$ or $8$. Complementary vertices have label sum $16$, so the same labels work for the folded hypercube.

\begin{remark}\label{rem:dyadic}
Theorem~\ref{cube}(a) includes prisms with either dimension a power of two and grids with all but one side a power of two. The proof does not extend directly when two orders $n_i$ are not powers of two, since the place values $\prod_{j<i}n_j$ then acquire odd factors. For $C_3\square C_3$, for example, the mixed-radix indices $1$ and $4$ are adjacent and give the labels $3$ and $9$. Other dyadic orderings can still exist: Section~\ref{rectangle} gives one for $C_3\square P_n$ and every $n$. For general side lengths the remaining sections use matching arguments instead.
\end{remark}

\section{Products of paths and cycles}\label{sec:explicit}

We prove Theorem~\ref{thm:explicit}. Three colours handle the prime $3$, complementary permissions handle intervals of primes up to $y$, and deletions handle larger primes. The Hall slack comes from a product-measure inequality, and it is compared multiplicatively with the errors in the permission law.

Throughout, $G=F_1\square\cdots\square F_\ell$, where each factor is a path or cycle of order $L_i\ge2$; we omit $P_1$ factors here, since they preserve the product up to isomorphism. Then $R=\prod L_i$, and we put $X=\log R$ and $t=\log X\ge54.4$. Vertices are tuples $v=(v_1,\dots,v_\ell)$ with $0\le v_i<L_i$, joined when they differ in one coordinate by one, or by $L_i-1$ if $F_i$ is a cycle. We have $\ell\le X/\log2$ and $\Delta(G)\le2\ell$.

\subsection{Colours and pools}
For $L\ge2$ write $L=3a+r$ with $0\le r<3$ and define a word $w_L$ of length $L$ over $\Z/3\Z$ by
\[
 w_L=(012)^a\ (r=0),\qquad w_L=(012)^a01\ (r=2),\qquad w_L=(012)^{a-1}0102\ (r=1).
\]

\begin{lemma}\label{lem:words}
For every $L\ge2$:
\begin{enumerate}
\item[(a)] consecutive letters of $w_L$ differ, and so do its last and first letters when $L\ge3$;
\item[(b)] in every interval $J$ of positions, each letter occurs between $|J|/3-1$ and $|J|/3+1$ times;
\item[(c)] with $e_c$ the unit vector of letter $c$, the count vector of $w_L$ is $(a,a,a)$ if $r=0$, $(a,a,a)+e_0$ if $r=1$, and $(a+1,a+1,a+1)-e_2$ if $r=2$;
\item[(d)] with $\omega=e^{2\pi i/3}$, $|\sum_{z<L}\omega^{w_L(z)}|\le L/2$.
\end{enumerate}
\end{lemma}
\begin{proof}
Parts (a), (c) and (d) are immediate from the definition; for (d) the sum is $0$, $1$ or $1+\omega$ in absolute value, and $L\ge2$. For (b), when $r\in\{0,2\}$ the word is a prefix of $012012\cdots$, whose intervals contain each letter $\fl{|J|/3}$ or $\ce{|J|/3}$ times. When $r=1$ the word agrees with that prefix except that its last two letters are $02$ instead of $20$. An interval avoiding both is as before. Otherwise it is a suffix $J'$ of the periodic part followed by one or both of the last two positions, or it is the last position alone. Since $J'$ ends at a fixed position, the deviation of its count vector from $(|J'|/3)(1,1,1)$ depends only on $|J'|$ modulo $3$, which leaves seven cases, each checked directly. The supplementary script also checks all intervals for $L\le300$.
\end{proof}

Colour $v$ by $\chi(v)=\sum_i w_{L_i}(v_i)\in\Z/3\Z$. Adjacent vertices differ in one coordinate, whose letter changes, so $\chi$ is proper. By Lemma~\ref{lem:words}(c) every factor count vector has the form $\alpha\mathbf 1+\epsilon e_c$ with $\epsilon\in\{0,\pm1\}$, where $\mathbf 1=(1,1,1)$. Cyclic convolution takes $\alpha\mathbf 1+\epsilon e_c$ and $\beta\mathbf 1+\epsilon' e_{c'}$ to $(3\alpha\beta+\alpha\epsilon'+\beta\epsilon)\mathbf 1+\epsilon\epsilon' e_{c+c'}$, which has the same form. By induction the colour classes have sizes $\fl{R/3}$ or $\ce{R/3}$, with the same multiplicities as the three residue classes modulo three among the labels $2j+1$, $0\le j<R$. Match each colour class with a residue class of the same size and call that residue class its \emph{pool}. Every pool is a progression with step $6$ and size $h\in\{\fl{R/3},\ce{R/3}\}$. Adjacent vertices receive labels from different pools, hence not both divisible by $3$.

\subsection{Prime intervals and the mask law}
Fix $s=0.31$ and $\kappa=(1-3s)/(1-s)=7/69$. Put $y=X^{5/2}$, so $\log y=2.5t$ and $h\ge\fl{e^X/3}\ge y+1$ for $t\ge54.4$. Put
\[
 K(t)=8+\frac{\log\log y-\log\log10^8+0.003}{0.37106}.
\]

\begin{lemma}\label{lem:k}
The primes in $[5,y]$ can be partitioned into intervals $I_1,\dots,I_k$, consecutive in increasing order, with
\[
 q_i:=1-\prod_{p\in I_i}(1-1/p)\le s\qquad(1\le i\le k)
\]
and $k\le K(t)$.
\end{lemma}
\begin{proof}
For the primes in $[5,10^8]$ take the seven intervals ending at $5$, $13$, $59$, $419$, $6581$, $348209$ and $10^8$. For each of them the supplementary script starts from $W=10^{18}$ and replaces $W$ by $\fl{W(p-1)/p}$ for each prime $p$ of the interval in turn. Flooring only decreases $W$, so $W/10^{18}$ is a lower bound for $\prod_{p\in I_i}(1-1/p)$. The smallest of the seven final values is $690001541125719327>0.69\cdot10^{18}$, so $q_i\le s$ for each of them. For the primes in $(10^8,y]$ use the greedy procedure with threshold $-\log(1-s)$, starting afresh. Each completed interval has $-\sum\log(1-1/p)$ above $-\log(1-s)-10^{-8}>0.37106$, because adding the next prime would exceed the threshold. By Rosser and Schoenfeld~\cite[(3.17), (3.18)]{RS} and $-\log(1-1/p)-1/p\le1/(2p(p-1))$, the total of $-\log(1-1/p)$ over $10^8<p\le y$ is at most $\log\log y-\log\log10^8+1/\log^2 10^8+10^{-8}$, and $1/\log^210^8+10^{-8}<0.003$. Add one for the last partial interval.
\end{proof}
The greedy construction follows Zhang and Li~\cite[Lemma 24.9]{ZL}, who close each group when its weight $-\sum\log(1-1/p)$ reaches $\log2$; here the threshold is $-\log(1-s)$, so that every $q_i\le s<1/3$.

Fix such a partition. The \emph{mask} $\rho(v)$ of a label $v$ is the set of indices $i$ such that some prime of $I_i$ divides $v$. Let $\nu_q$ be the law of a random subset of $\{1,\dots,k\}$ containing each $i$ independently with probability $q_i$, and let $\nu_{1/3}$ be the analogous law with all probabilities $1/3$.

\begin{lemma}\label{lem:transfer}
Let $\sigma=\sum_{5\le p\le y}1/p$, let $L\ge1$ and put $\epsilon_0=2\sigma^{L+1}/(L+1)!+y^{L+1}/h$. Let $\mu$ be the empirical mask law of a pool of size $h$. Then $|\mu(\mathcal U)-\nu_q(\mathcal U)|\le3^k\epsilon_0$ for every family $\mathcal U$ of subsets of $\{1,\dots,k\}$, and $\mu(\emptyset)\ge(1-s)^k-\epsilon_0$.
\end{lemma}
\begin{proof}
For a set $S$ of primes in $[5,y]$ let $A_S(v)$ indicate that no prime of $S$ divides $v$, and let $\omega_S(v)$ count the primes of $S$ dividing $v$. Pointwise, $A_S=\sum_{j\le\omega_S}(-1)^j\binom{\omega_S}{j}$, and truncating at $j\le L$ errs by at most $\binom{\omega_S}{L+1}$. A squarefree $d$ composed of primes of $S$ is coprime to the step $6$, so the pool contains $h/d+\theta$ multiples of $d$ with $|\theta|<1$. In the model where each prime divides independently with probability $1/p$, the mean of $\binom{\omega_S}{j}$ is the elementary symmetric sum $e_j\le\sigma^j/j!$. The empirical $(L+1)$st binomial moment is at most $e_{L+1}+\binom{\pi(y)}{L+1}/h$. Thus the two truncation errors and the discrepancies through degree $L$ give
\[
 \Bigl|\frac1h\sum_{v}A_S(v)-\prod_{p\in S}(1-1/p)\Bigr|
 \le 2e_{L+1}+\frac1h\sum_{j\le L+1}\binom{\pi(y)}{j}\le\epsilon_0 .
\]
The last bound counts distinct squarefree products at most $y^{L+1}$, including $1$. For a fixed mask $P$, the indicator of $\rho(v)=P$ equals $\sum_{T\subseteq P}(-1)^{|T|}A_{S(T\cup P^c)}$, where $S(\cdot)$ is the union of the corresponding intervals, and the same identity holds in the model. Hence $|\mu(P)-\nu_q(P)|\le2^{|P|}\epsilon_0$. Summing over $P\in\mathcal U$ gives at most $\sum_P2^{|P|}\epsilon_0=3^k\epsilon_0$. Finally $\nu_q(\emptyset)=\prod(1-q_i)\ge(1-s)^k$.
\end{proof}

\begin{lemma}\label{lem:gap}
Let $\mathcal U$ be a nonempty family of subsets of $\{1,\dots,k\}$, closed under supersets, with $\emptyset\notin\mathcal U$, and put $u=\nu_{1/3}(\mathcal U)$. Then $3^{-k}\le u\le1-(2/3)^k$ and
\[
 \nu_q(\mathcal U)\le u-\kappa u(1-u).
\]
\end{lemma}
\begin{proof}
The bounds on $u$ come from the full set and the empty set. Let $g(p)$ be the probability of $\mathcal U$ when every element is included independently with probability $p$. Since $\mathcal U$ is increasing and $q_i\le s$, we have $\nu_q(\mathcal U)\le g(s)$. We use a standard inequality, which also appears in Lemma~\ref{lem:slack}. The Efron--Stein inequality~\cite{ES} bounds the variance $g(1-g)$ of the indicator of $\mathcal U$ by the sum over coordinates of the expected conditional variances. For an increasing indicator these equal $p(1-p)$ times the pivotal probabilities, whose sum is $g'(p)$ by Russo's formula~\cite{Russo}. Thus $g(1-g)\le p(1-p)g'$, so $\log(g/(1-g))-\log(p/(1-p))$ is nondecreasing. With $e^\Lambda=(1-s)/(2s)$, integration from $s$ to $1/3$ gives $g(s)\le u/(u+e^\Lambda(1-u))$, hence
\[
 u-g(s)\ge\frac{u(1-u)(e^\Lambda-1)}{u+e^\Lambda(1-u)}\ge u(1-u)(1-e^{-\Lambda})=\kappa u(1-u).\qedhere
\]
\end{proof}

\subsection{Bands and permissions}
Put $B=3^k$ and list all maps $f_1,\dots,f_B$ from $\{1,\dots,k\}$ to $\Z/3\Z$. A \emph{band structure} is a partition $V(G)=V_0\sqcup V_1\sqcup\cdots\sqcup V_B$ such that no edge joins $V_j$ to $V_{j'}$ for distinct $j,j'\ge1$. Give $v\in V_j$, $j\ge1$, the \emph{permission} $f_j^{-1}(\chi(v))$, and give $v\in V_0$ the empty permission. Adjacent vertices then have disjoint permissions: in a common $V_j$ their colours differ, and otherwise one of them lies in $V_0$. For a uniformly random map $f$, the set $f^{-1}(c)$ has law $\nu_{1/3}$.

\begin{lemma}\label{lem:bands}
Put $n_*=13\cdot4.5^k/\kappa$. There is a band structure with
\begin{equation}\label{eq:bandmass}
 |V_j\cap\chi^{-1}(c)|\ge(1-\epsilon_1)\,|\chi^{-1}(c)|/B\qquad(1\le j\le B,\ c\in\Z/3\Z),
 \qquad\epsilon_1\le\tfrac\kappa2(2/3)^k,
\end{equation}
provided that either some factor has order at least $n_*$, or $b=\fl{\ell/2}$ satisfies $b\ge81\pi\cdot20.25^k/\kappa^2$ and $4\cdot2^{-(\ell-b)}\le\frac\kappa4(2/3)^k$.
\end{lemma}
\begin{proof}
\emph{Case 1: a factor of order $n\ge n_*$.} Split its coordinate range $[0,n)$ into $B$ consecutive pieces of lengths $\fl{n/B}$ or $\ce{n/B}$. Let $V_j$ consist of the vertices whose coordinate lies in piece $j$ but is neither its first nor its last element, and let $V_0$ be the rest. An edge between $V_j$ and $V_{j'}$ would change this coordinate between pieces, which forces both endpoints to the ends of pieces. Fix the other coordinates. Along the resulting line the colour is $w_n$ plus a constant, so by Lemma~\ref{lem:words}(b) each colour occurs at least $(n/B-3)/3-1$ times in the interior of piece $j$. There are $R/n$ lines and $|\chi^{-1}(c)|\le(R+2)/3$, so the ratio in~\eqref{eq:bandmass} is at least $(1-6B/n)R/(R+2)$. Hence $\epsilon_1\le6B/n+2/R\le\frac{6}{13}\kappa(2/3)^k+2/R\le\frac\kappa2(2/3)^k$.

\emph{Case 2: the conditions on $b$.} Let the level $\lambda(v)$ be the number of odd coordinates among $v_1,\dots,v_b$. An edge changes $\lambda$ by at most one, also across a cycle closure. For a uniform vertex the coordinates are independent and $\Pr(v_i\text{ odd})=\fl{L_i/2}/L_i\in[1/3,1/2]$. Since $|1-p+pe^{i\theta}|\le\exp(-\tfrac49\sin^2(\theta/2))$ for $p(1-p)\ge2/9$, and $|\sin(\theta/2)|\ge|\theta|/\pi$ for $|\theta|\le\pi$, Fourier inversion bounds every atom of $\lambda$ by
\[
 \alpha=\frac1{2\pi}\int_{\mathbb R}e^{-4b\theta^2/(9\pi^2)}\,d\theta=\frac34\sqrt{\pi/b}.
\]
Let $F$ be the distribution function of $\lambda$ and $i_j$ the least level with $F(i_j)\ge j/B$, with $i_0=-1$. Band $j$ consists of the levels in $(i_{j-1},i_j]$ and has mass above $1/B-\alpha$. Let $V_j$ consist of the vertices in band $j$ other than its least and largest level; its mass is above $1/B-3\alpha$, which is positive because $3B\alpha<1$ under the hypotheses. Levels in different $V_j$ differ by at least three, so no edge joins them. Write $\chi=\chi_1(v_1,\dots,v_b)+\chi_2(v_{b+1},\dots,v_\ell)$. By Lemma~\ref{lem:words}(d) each factor colour has nontrivial Fourier coefficient at most $1/2$ in modulus, so conditionally on $v_1,\dots,v_b$ each colour has probability within $\delta=\frac23 2^{-(\ell-b)}$ of $1/3$. Hence the ratio in~\eqref{eq:bandmass} is at least $(1/3-\delta)(1/B-3\alpha)/(1/3+\delta)\cdot B\ge(1-3B\alpha)(1-6\delta)$. The hypotheses give $3B\alpha\le\frac\kappa4(2/3)^k$ and $6\delta\le\frac\kappa4(2/3)^k$.
\end{proof}

\subsection{Completion}
Let $J=\log(2R)/\log y$, which exceeds the number of distinct primes above $y$ dividing any label, and put $\eta=4\cdot2\ell\cdot J/y$.

\begin{proof}[Proof of Theorem~\ref{thm:explicit}]
Use the band structure of Lemma~\ref{lem:bands}: Case~1 if some factor has order at least $n_*$, and otherwise Case~2, where $R<n_*^{\ell}$ gives $\ell>X/\log n_*$. Choose $L+1=\fl{\sqrt X}$ in Lemma~\ref{lem:transfer}. We need the hypotheses of Case~2, with $\ell>X/\log n_*$, and
\begin{equation}\label{eq:final}
 2^k\eta+3^k\epsilon_0<\tfrac\kappa2\,3^{-k}(1-3^{-k}),\qquad (1-s)^k-\epsilon_0>2\eta .
\end{equation}
Every one of these conditions becomes harder as $k$ grows, and $k\le K(t)$. Lemma~\ref{lem:tail} below verifies them for every $t\ge54.4$.

Process the colours $0,1,2$ in turn. A label $v$ of the current pool is \emph{compatible} with a site $x$ of the current colour if $\rho(v)$ is contained in the permission of $x$ and $v$ shares no prime above $y$ with the label of any already assigned neighbour of $x$. Small primes are then safe: $2$ divides no label, $3$ is handled by the pools, and a prime in $[5,y]$ cannot divide two adjacent labels because adjacent permissions are disjoint. Primes above $y$ are tested at the later endpoint of each edge.

\emph{Deletions.} A label in an earlier pool, of size at most $h+1$, divisible by a prime $p>y$ is one of at most $(h+1)/p+1$ such labels, and its vertex has at most $\Delta\le2\ell$ neighbours. Two earlier pools contribute, so a fixed label is incompatible, through primes above $y$, with at most $2J\cdot2\ell((h+1)/y+1)\le\eta h$ sites. Conversely a site loses at most $2\ell J(h/y+1)\le\eta h$ labels.

\emph{Hall's condition.} Let $\mathcal X$ be a set of labels in the current pool. Suppose first that no label of $\mathcal X$ has empty mask. Let $\mathcal U$ be the upward closure of the masks occurring in $\mathcal X$ and $u=\nu_{1/3}(\mathcal U)$. Choose one representative in $\mathcal X$ of each minimal element of $\mathcal U$; there are fewer than $2^k$. A site whose permission lies in $\mathcal U$ contains a minimal mask and is compatible with its representative unless that representative is deleted there. By~\eqref{eq:bandmass}, the permission law of the current colour is at least $(1-\epsilon_1)\nu_{1/3}$ on every family. Using Lemmas~\ref{lem:transfer} and~\ref{lem:gap},
\[
 \frac{|N(\mathcal X)|}h\ge(1-\epsilon_1)u-2^k\eta,\qquad
 \frac{|\mathcal X|}h\le\mu(\mathcal U)\le u-\kappa u(1-u)+3^k\epsilon_0 .
\]
By concavity, $u(1-u)$ on $[3^{-k},1-3^{-k}]$ is minimized at the endpoints. Since $\epsilon_1\le\frac\kappa2(2/3)^k\le\frac\kappa2(1-u)$, we get $\kappa u(1-u)-\epsilon_1u\ge\frac\kappa2u(1-u)\ge\frac\kappa2 3^{-k}(1-3^{-k})$, and~\eqref{eq:final} gives $|N(\mathcal X)|>|\mathcal X|$.

Suppose next that $\mathcal X$ contains a label $v_0$ of empty mask. It is compatible with all but at most $\eta h$ sites, which settles the case $|\mathcal X|\le(1-\eta)h$. Otherwise fewer than $\eta h$ labels lie outside $\mathcal X$. Every site is compatible with at least $(\mu(\emptyset)-\eta)h>\eta h$ labels of empty mask, by~\eqref{eq:final}, so one of them lies in $\mathcal X$, and $N(\mathcal X)$ is the whole colour class.

Hall's theorem~\cite{Hall} completes each colour, and the labeling is a bijection because pools partition the labels and colour classes partition the vertices.
\end{proof}

\begin{lemma}\label{lem:tail}
For every $t\ge54.4$ the hypotheses of Case~2 of Lemma~\ref{lem:bands}, with $\ell>X/\log n_*$, and both inequalities in~\eqref{eq:final} hold.
\end{lemma}
\begin{proof}
Put $v=t-54.4$ and $z=13.396+0.05v$. Since $K(54.4)<13.396$ and $K'(t)=1/(0.37106\,t)<0.05$ for $t\ge54.4$, we have $k\le z$. Moreover $k\ge8$, since Lemma~\ref{lem:k} uses seven intervals below $10^8$ and at least one above. All quantities below are evaluated at $t=54.4$ in the supplementary script, in interval arithmetic.

\emph{Case~2.} We have $\log n_*=\log(13/\kappa)+k\log4.5\le A:=25.01+0.076v$. With $\ell>e^t/A$, $2b\ge\ell-1$ and $81\pi/\kappa^2<24726$, the condition on $b$ follows from
\[
 A\,(49452\cdot20.25^{z}+1)<e^t .
\]
At $v=0$ the left side is below $3.92\cdot10^{23}$ and the right side exceeds $4.22\cdot10^{23}$. The logarithmic derivative in $t$ of the left side is at most $0.076/25.01+0.05\log20.25<0.155<1$, so the inequality persists for all $t\ge54.4$. The condition on $\ell-b\ge\ell/2$ asks that $(\ell/2)\log2\ge\log(16/\kappa)+k\log1.5$. It holds because $e^t\log2/(2A)$ exceeds $\log(16/\kappa)+z\log1.5$ at $v=0$ and has the larger logarithmic derivative.

\emph{The error terms.} With $X=e^t$, $J\le(e^t+1)/(2.5t)$ and $\ell\le e^t/\log2$, we get $\eta\le8(1+e^{-t})e^{-t/2}/(2.5t\log2)\le0.09\,e^{-t/2}$. By Rosser and Schoenfeld, $\sigma\le\log(2.5t)+0.2615-5/6+1/(2(2.5t)^2)\le\log t+0.35$. Let $m=L+1=\fl{e^{t/2}}$ and use $m!\ge(m/e)^m$ and $h\ge R/3.1$. Then
\[
 \frac{e\sigma}{m}\le\frac{e(\log t+0.35)}{e^{t/2}-1}\le e^{-t/3},\qquad
 2.5te^{t/2}+\log3.1+t\le e^t .
\]
Both comparisons hold at $t=54.4$, and the ratio of the left side to the right side decreases in $t$. The first gives $2\sigma^m/m!\le2e^{-mt/3}\le e^{-t}$, and the second gives $y^m/h\le e^{-t}$. Thus $\epsilon_0\le2e^{-t}$.

\emph{The inequalities~\eqref{eq:final}.} Multiply the first by $3^k$. Its right side becomes $\frac\kappa2(1-3^{-k})\ge\frac\kappa2(1-3^{-7})>0.05$, so it suffices that
\[
 0.09\cdot6^{z}e^{-t/2}+2\cdot9^{z}e^{-t}<0.05 .
\]
The second inequality follows from $(2e^{-t}+0.18e^{-t/2})\,0.69^{-z}<1$. At $v=0$ the left sides are below $0.004$ and $10^{-9}$ respectively. Every term decreases in $t$, since $0.05\log6<1/2$, $0.05\log9<1$ and $0.05\log(1/0.69)<1/2$.
\end{proof}

\begin{remark}
As an independent check, the supplementary script also verifies the conditions of Lemma~\ref{lem:tail} directly, in interval arithmetic with outward rounding, on the $4560$ subintervals $[n/100,(n+1)/100]$ of $[54.4,100]$, taking $k=\fl{K}$ at the right endpoint. The smallest lower bound for a logarithmic margin there is $1.29$, in the condition on $b$.
\end{remark}

\begin{remark}
The binding condition is Case~2, where the atoms of the level distribution must be small compared with $B^{-1}(2/3)^k\approx4.5^{-k}$. The constants $s=0.31$, $y=X^{5/2}$ and $10^8$ were chosen by a small search, and the threshold was not optimized further. For products with all but one factor bipartite, Corollary~\ref{boxes} gives far smaller thresholds.
\end{remark}

\section{Bipartite base graphs}\label{sec:thm9}

We prove Theorem~\ref{bip} and Corollary~\ref{boxes}. Parts~(a) and~(b) are proved in Sections~\ref{walksec}--\ref{sec:hall} and part~(c) in Section~\ref{sec:asym}. Each base vertex indexes a row of $n$ positions. A common walk on residues modulo a primorial makes every pool independent and safe at small primes (Section~\ref{walksec}). Complementary sets of prime intervals, assigned within time blocks, then handle the primes up to $y=e^{x/7}$, and a Hall argument handles the rest (Sections~\ref{sec:masks}--\ref{sec:hall}).

\subsection{Balancing residues on a cycle}\label{walksec}
Each base vertex indexes a row of $n$ positions. The following walk lets us adjust the residue counts in one row independently of the others.

\begin{lemma}[A common walk with local corrections]\label{walk}
Let $M\ge3$ be odd and $n\ge M(4M+4)$. For every row $i$, specify a side $\sigma_i\in\{0,1\}$ and a starting index $d_i$. There are residues $c_i(t)\in\Z/M\Z$, $0\le t<n$, with the following properties.
\begin{enumerate}
\item The row multiset is that of $d_i,d_i+1,\ldots,d_i+n-1$ modulo $M$.
\item At equal $t$ the residue on a side-one row minus that on a side-zero row is $1$ or $2$ modulo $M$. Across consecutive $t$ on any two rows of the same side, including across closure, differences lie in $\{\pm1,\pm2\}$.
\item In a common final segment of length a positive multiple of $M$, the residues are $t-L+\sigma_i$ where $L$ is the length of the initial segment. In that initial segment each residue occurs at most $4M+3$ times in each row.
\end{enumerate}
\end{lemma}
\begin{proof}
Set $K=2M$. Choose the unique even $0\le r<2M$ congruent to $n$ modulo $M$. Let $L=M(2K+1)+r$. Form a cyclic word $z$ beginning with $r/2$ copies of the pair $(0,1)$, followed, for $x=0,\ldots,M-1$ in order, by
\[
             (x,x+1)^K,\ x .
\]
Here the exponent denotes repetition and arithmetic is modulo $M$. Finish with $(n-L)/M$ copies of $(0,1,\ldots,M-1)$. All transitions are by $\pm1$. Before corrections the row values are $z_t+\sigma_i$.

In the block for $x$, a side-zero row can lower any of the $K$ occurrences of $x$ after the first to $x-1$. Each has neighbours $x+1$ in the underlying word, including at the block boundary. A side-one row can raise any of the $K$ high entries $x+2$ to $x+3$. Its neighbouring values on the same side are $x+1$. The eligible sites for the two sides are disjoint in time, and sites for a given side are never consecutive. Thus all choices preserve property 2, even for different rows at consecutive times.

Since $L\le M(4M+1)+2M-2$ and $L\equiv n\pmod M$, the final segment has length at least $M$. Each residue occurs $q=(n-r)/M$ times before counting the initial pairs. Indeed the long blocks together contribute $K+1$ low and $K$ high occurrences per residue, and the last segment is uniform. The initial pairs contribute a nonnegative vector of sum $r$. Each desired count is at least $q$, so the desired excess over $q$ is also nonnegative of sum $r$. In one row let $a_j$ be current count minus desired count at residue $j$. Orient the residue cycle by step $\epsilon=-1$ for side zero and $+1$ for side one. The flow equations
\[
                   F_j-F_{j-\epsilon}=a_j
\]
have an integer solution by cumulative summation, since $\sum a_j=0$. Subtract the smallest flow. The largest resulting flow is at most $\sum_j(a_j)_+\le r<K$. At each $j$ change $F_j$ of its original eligible occurrences to $j+\epsilon$. The changes use distinct original sites. In particular no moved entry has to move again. This gives property 1. Subtracting the equal counts of the final segment leaves at most $\ce{L/M}\le4M+3$ per residue in the initial segment.
\end{proof}
\paragraph{Example of the walk.}
Let $M=3$, $n=50$. Then $K=6$, $r=2$, $L=41$, and the word is
\[
 (0,1)\ (0,1)^6\,0\ (1,2)^6\,1\ (2,0)^6\,2\ (0,1,2)^3.
\]
A side-zero row beginning at $d_i=1$ needs counts $(16,17,17)$ instead of $(17,17,16)$. Change the trailing zero of the first long block to 2. Its neighbours, the last high letter of the first block and the first letter of the next, are both 1. This is the flow $F_0=1$, $F_1=F_2=0$ in the negative direction. In general the trailing $x$ supplies the last of the $K$ eligible low entries, while the first $x$ is never changed.

\subsection{Pools and a short sieve}\label{sec:pools}
\begin{lemma}[Pools]\label{lem:pools}
Let $q\ge8$ be an integer with $q\le(\log n)/4$, and put $M=\prod_{3\le p\le q}p$, $H=\fl{n/M}$ and $E=4M+5$. Let $G$ be a graph as in Theorem~\ref{bip}(a), with its chosen bipartition, or as in Theorem~\ref{bip}(b). There is a partition of the labels $\odd_{mn}$ into \emph{pools} and of the sites into classes of equal sizes, matched one to one, with the following properties.
\begin{enumerate}
\item[(i)] Each pool is a progression of step $2M$ and size at least $H$. In case~(a) the pools of row $i$ partition $\{2j+1:in\le j<(i+1)n\}$ and have sizes $H$ or $H+1$. In case~(b) the pool sizes differ by at most one.
\item[(ii)] Each class is independent, and every assignment of labels to sites respecting the pools is safe at every prime $p\le q$, including on the closing edges.
\item[(iii)] In case~(a), outside an exceptional set of at most $E$ sites per class, each direction of adjacency maps the class injectively into one other class, and there are at most $\Delta(F)+2$ directions. In case~(b) there are no exceptional sites. In both cases, write $r_{CB}$ for the largest number of non-exceptional sites of a class $C$ adjacent to one site of another class $B$; the \emph{multiplicity sum} $\sum_{B\ne C}r_{CB}$ is at most $\Delta(F)+2$ in case~(a) and at most $4\Delta(G)$ in case~(b).
\item[(iv)] For every prime $p>q$, a pool of size $h$ contains $h/p+\theta$ multiples of $p$ with $|\theta|<1$, and every pool of size at most $h+1$ contains at most $h/p+1$ of them.
\end{enumerate}
\end{lemma}
\begin{proof}
We have $M\le4^q$ by induction on the primorial. At $2s+1$ the primes above $s+1$ through $2s+1$ divide $\binom{2s+1}{s}\le 4^s$, and even integers above two add no prime. Thus $n\ge e^{4q}\ge 4M^2+4M$, so Lemma~\ref{walk} applies. Use it with $d_i=in$, side zero on $A$ and side one on $B$.

\emph{Case (a).} In row $i$ the sites with residue $c$ receive the labels $2j+1$ with $in\le j<(i+1)n$ and $j\equiv c\pmod M$. By Lemma~\ref{walk}(1) the counts agree, and each pool has size $H$ or $H+1$. The row-dependent starts are needed here, since a common start could give the wrong multiplicities when $M\nmid n$. By Lemma~\ref{walk}(2) the indices on adjacent sites differ by a unit modulo $M$, including on the twist, which preserves sides. A common prime $p\le q$ of two such labels would divide twice this difference, which is impossible. Two sites of one class have equal residues, so they are not adjacent.

Charge the initial segment and both endpoints of the final segment as exceptional; by Lemma~\ref{walk}(3) this is at most $E$ sites per class. On the other sites each time direction leads to a single residue in the same row and each base neighbour leads to a single residue in its row. These maps are injective because the target time determines the source time. Even when images overlap, each direction contributes at most one to the multiplicity sum. The endpoints of the twist are exceptional, but they still undergo all edge tests.

\emph{Case (b).} Aggregate all rows by index residue. The union of the row intervals is $[0,mn)$, so these progressions have sizes differing by at most one and minimum size at least $H$. Their independence and small-prime safety follow from both cross-row assertions of Lemma~\ref{walk}(2), including across closure. A residue sees only its four possible shifts $\pm1,\pm2$, so the multiplicity sum is at most $4\Delta(G)$, with no exceptions.

\emph{Part (iv).} The step $2M$ is invertible modulo $p$, so the multiples of $p$ in a progression occupy one residue class of its index. A progression of length $h'$ thus contains $\fl{h'/p}$ or $\ce{h'/p}$ multiples, and $\ce{(h+1)/p}\le h/p+1$.
\end{proof}

\begin{lemma}[A short sieve]\label{lem:sieve}
We use Rosser and Schoenfeld~\cite[Theorem 5 and its corollary, (3.17)--(3.20)]{RS}. For $x>1$ the error in $\sum_{p\le x}1/p-\log\log x$ relative to its limiting constant lies between $-1/(2\log^2 x)$ and $1/\log^2 x$, with upper bound $1/(2\log^2 x)$ for $x\ge286$. For a finite set $\mathcal P$ of primes above $q$, put $S=\sum_{p\in\mathcal P}1/p$. For any positive odd $k$ the fraction in a pool avoiding all these primes is at least
\begin{equation}\label{shortsieve}
 \exp\big(-S-1/(2q)\big)-\frac{S^{k+1}}{(k+1)!}-\frac{N_k}{H},
\end{equation}
where $N_k$ counts the distinct nonempty products of at most $k$ different primes in $\mathcal P$.
\end{lemma}
\begin{proof}
We have $-\log(1-1/p)\le1/p+1/(2p(p-1))$ by the logarithmic series. Summing the second term over all integers above $q$ costs $1/(2q)$. This proves the exponential lower bound for the independent product. The Bonferroni sums through $k$ and $k+1$ bracket that product and differ by at most $S^{k+1}/(k+1)!$. The degree-$k$ lower sum also applies to the actual pool. Each product occurs once by unique factorization, and its divisibility frequency differs from the reciprocal by at most $1/h$ because the step $2M$ is invertible modulo the product. No independence of actual divisibility events is assumed.
\end{proof}

\subsection{Masks and permissions}\label{sec:masks}
For the rest of this section put $x=\log n\ge1024$, $y=e^{x/7}$ and $D=n^{1/7}/(2x^3)$, and assume the hypotheses of Theorem~\ref{bip}.

\emph{The pools.} Apply Lemma~\ref{lem:pools} with the fixed cutoff $q=32$. Thus $M=\prod_{3\le p\le32}p=100280245065$, $H=\fl{n/M}\ge e^{x-26}$ and $E=4M+5$. In case~(a) use the row pools, and in case~(b) the aggregated pools. In either case every pool size $h$ is at least $H$, the progression step is $2M$, the multiplicity sum is at most $D$, and relevant target pools have size at most $h+1$. In case~(a) the exception charge $E$ covers the irregular part and the twist; in case~(b) no such charge is needed.

Put $w=y^{0.52}$. Separate the top intervals
\[
 B_1=(y^{0.65},y],\qquad B_2=(w,y^{0.65}].
\]
One-sided bounds for increasing events avoid high powers of large primes.
Put $\rho=5/8$, $y_j=w^{\rho^j}$ and let $k$ be least with $y_k\le32$. The remaining (core) intervals are
\[
 I_j=(\max(32,y_{j+1}),y_j],\qquad 0\le j<k .
\]
A mask records the intervals containing a prime divisor of the label. Write $N=4\cdot2^k$ for the number of masks. Since $1<\log 2/\log(8/5)<3/2$,
\[
 x/12\le 4\frac{\log w}{\log32}\le N
 \le8\left(\frac{0.52x}{7\log32}\right)^{3/2}<x^{3/2}/39,\qquad k\le x.
\]

\begin{lemma}[Permissions]\label{lem:perm}
Sites can be given permissions, each a mask or empty, such that adjacent sites, including those across block seams and the twist, have disjoint permissions. For every family $\mathcal U$ of masks, at least $(|\mathcal U|/N-0.001/N)h$ sites of a pool of size $h$ have permission in $\mathcal U$. A label may be placed at a site only if its mask is contained in the permission.
\end{lemma}
\begin{proof}
Divide the common final segment as evenly as possible into $N/2$ consecutive blocks, one per complementary pair $\{A,A^c\}$. In each interior give $(i,t)$ permission $A$ or $A^c$ according to the parity of $t+\sigma_i$, consistently across rows. Give empty permission to the first and last sites of \emph{every} block in each row and to the entire initial segment. Adjacent permissions are disjoint even across seams and the twist. A site's permission must contain its label's mask.

In a row pool of size $h$ each permission occurs at least $h/N-(4M+10)$ times. Indeed $(n-L)/M\ge h-(4M+3)$ by Lemma~\ref{walk}. Each block has length at least $2(n-L)/N-1$, leaving at least $2(n-L)/N-3$ times after both deletions. Counting a residue loses at most one from division by $M$, and taking one parity loses at most one more after halving since $M$ is odd. Thus permissions of uniform mass $u$ occupy at least
\begin{equation}\label{permit}
 (u-0.001/N)h
\end{equation}
sites, since $N^2(4M+10)/H<0.001$. For an aggregate pool the same permission family is used in all rows. Sum~\eqref{permit} with the individual row sizes $h_i$ to obtain the bound with $h=\sum_i h_i$.
\end{proof}

\subsection{Comparison with the independent model}
\begin{lemma}[Core mask law]\label{lem:core}
Let $\nu$ be the law of the core mask when every prime hits independently with probability $1/p$, and let $\mu_0$ be the empirical core mask law of any pool. For every family $\mathcal A$ of core masks,
$0.90\nu(\mathcal A)-0.001/N\le\mu_0(\mathcal A)\le1.106\nu(\mathcal A)+0.001/N$. Every divisor in the polynomials used has size at most $y^{6.62}$.
\end{lemma}
\begin{proof}
Let $\nu$ be the core mask law when primes hit independently with probabilities $1/p$. The intervals are disjoint, hence the bits independent. Put $S_j=\sum_{p\in I_j}1/p$. Write $a=\log\max(32,y_{j+1})$ and $b=\log y_j$. Then $a\le b\le 1.6a$ and the estimates of Rosser and Schoenfeld in Lemma~\ref{lem:sieve} give
\[
 S_j\le\log(b/a)+1/(2a^2)+1/b^2
 \le \log(1.6)+(1/2+1/1.6^2)/\log^2 32<0.545,
\]
since $(\log b+1/b^2)^\prime=(b^2-2)/b^3>0$ for $b\ge a\ge\log32$. Thus first set $b=1.6a$, then minimize $a$. By the logarithmic estimate behind~\eqref{shortsieve} the hit probability is at most $1-e^{-0.545-1/64}<0.43$.

Let $\mu_0$ be the empirical core mask law in any one pool. For every family $\mathcal A$ we claim
\begin{equation}\label{masklaw}
 0.90\nu(\mathcal A)-0.001/N\le\mu_0(\mathcal A)
 \le1.106\nu(\mathcal A)+0.001/N .
\end{equation}
For one exact mask write $v_j$ for the number of distinct prime factors in interval $j$ and $F_j$ for the indicator of the required event. Put
\[
 r_j=2+2\lfloor(j+1)/4\rfloor .
\]
The expensive first three intervals receive the shortest truncations. For avoidance take
\[
 U_j=\sum_{i=0}^{r_j}(-1)^i\binom{v_j}{i},\qquad
 G_j=\binom{v_j}{r_j+1}.
\]
For a hit take
\[
 U_j=\sum_{i=1}^{r_j+1}(-1)^{i+1}\binom{v_j}{i},\qquad
 G_j=\binom{v_j}{r_j+2}.
\]
Bonferroni gives $0\le F_j\le U_j$ and $U_j-F_j\le G_j$. Consequently
\[
 \prod U_j-\sum_j G_j\prod_{i\ne j}U_i
 \le\prod F_j\le\prod U_j .
\]
Let $f_j$ be the model mean of $F_j$. An impossible mask involving a hit in an empty interval has probability zero in both measures, so assume all $f_j>0$. For avoidance $f_j\ge0.57$, and for a hit $f_j\ge1-e^{-S_j}\ge S_j/2$. The model mean of $\binom{v_j}{a}$ is at most $S_j^a/a!$. For $j=0,1,2$ the lower endpoint has logarithm at least $(5/8)^3\log w>18$. Hence $S_j<0.474$ by the same reciprocal estimate. In both cases
\[
 \mathbb E G_j/f_j\le\eta_j=
 \frac{c_j^{r_j+1}}{0.57(r_j+1)!},\qquad
 c_j=\begin{cases}0.474&j<3,\\0.545&j\ge3.\end{cases}
\]
The first three terms are below $0.0312$ each. Subsequent groups of four start below $0.00071$ per term and decrease by a factor below $0.008$ per group. Thus $\sum_j\eta_j<0.10$.
By independence the upper product has mean at most $e^{0.10}\prod f_j$. The lower polynomial has mean
\[
 \left(\prod_j\mathbb E U_j\right)
 \left(1-\sum_j\mathbb E G_j/\mathbb E U_j\right)
 \ge0.90\prod_j f_j .
\]
In each product, disjoint prime intervals give distinct squarefree divisors with unit absolute coefficients. Write
\[
 b_*=\sum_{j\ge0}(r_j+1)\rho^j
 =\frac3{1-\rho}+\frac{2\rho^3}{(1-\rho)(1-\rho^4)}<9.54 .
\]
The upper product has divisors at most $w^{b_*}$, and the single gap in each correction raises this bound to at most $w^{b_*+1}$. Even multiplying the upper product by one prime count from each top interval costs at most $w^{b_*}y^{1.65}$. Both bounds are below $y^{6.62}$. Each divisor costs at most $1/H$ in passing to the progression, by invertibility of the step. In particular~\eqref{masklaw} follows by summing over core masks, since
\[
 N^2(k+4)y^{6.62}/H\le x^3(x+4)e^{26-19x/350}/39^2<0.001 .
\]
\end{proof}

\begin{lemma}[Slack for core families]\label{lem:slack}
For every nonempty proper family $\mathcal U$ of core masks closed under supersets, with $u=4|\mathcal U|/N$, we have $\mu_0(\mathcal U)\le u-0.103/N$.
\end{lemma}
\begin{proof}
Let $\mathcal U$ be a nonempty proper family of core masks closed under supersets, and put $u=4|\mathcal U|/N$. We show that
\begin{equation}\label{maskgap}
                 \mu_0(\mathcal U)\le u-0.103/N .
\end{equation}
Let $g(p)$ be its probability under independent coordinates of common parameter $p$. Coupling by independent uniform random variables gives $\nu(\mathcal U)\le g(0.43)$, and $g(1/2)=u$. We use the elementary product-measure inequality obtained from the Efron--Stein inequality and the Margulis--Russo formula, as follows.
\[
 g(p)(1-g(p))\le p(1-p)g'(p).
\]
Indeed the variance of any function of independent coordinates is at most the sum of its expected one-coordinate conditional variances, each taken with the other coordinates fixed. This follows by induction from the variance decomposition upon averaging the last coordinate, using Jensen's inequality for the squared differences of the averaged function. For an increasing indicator the squared difference on changing one bit from zero to one equals the difference itself. The sum of the expected differences is $g'(p)$ by differentiating the multilinear probability polynomial along the diagonal.

Integrating the derivative of $\log(g/(1-g))$ from $0.43$ to $1/2$ gives
\[
 \nu(\mathcal U)\le\frac{0.43u}{0.43u+0.57(1-u)} .
\]
For $u\le1/2$ this is at most $0.86u$. For $u\ge1/2$ the complementary probability is at least $1.14(1-u)$. Apply~\eqref{masklaw} to the smaller uniform side, using $1.106\cdot0.86<0.952$, $0.90\cdot1.14=1.026$ and $\min(u,1-u)\ge4/N$. This proves~\eqref{maskgap}.
\end{proof}

\begin{lemma}[Full masks]\label{lem:full}
For every nonempty proper family $\mathcal U$ of full masks closed under supersets, with $u=|\mathcal U|/N$, the empirical law $\mu$ of the full mask satisfies $\mu(\mathcal U)\le u-0.02/N$.
\end{lemma}
\begin{proof}
Let $\mu$ be the empirical law of the full mask. Fix a core mask $C$ and let $R_C$ be the model mean of its upper product. Put $\epsilon=(k+4)y^{6.62}/H$. The lower polynomial gives $\mu_0(C)\ge0.90R_C-\epsilon$. Write $V_i$ for the number of distinct prime factors in $B_i$ and $s_i$ for the corresponding reciprocal sum. By the same prime estimates,
\[
 s_1<0.432,\qquad s_2<0.224,\qquad s_1+s_2<0.655 ,
\]
using $\log w\ge70$ and applying the estimate once to the union for the last bound.

A nonconstant increasing event $L$ on two bits requires one specified hit, both hits or either hit. The respective majorants $V_i,V_1V_2,V_1+V_2$ have means $s_i,s_1s_2,s_1+s_2$, each at most $0.90(a-0.015)$ for its fair mass $a=1/2,1/4,3/4$ respectively. Multiply the majorant by the core upper product. Independence in the model and the divisor bounds above give
\[
 \mu(C,L)\le0.90(a-0.015)R_C+\epsilon
 \le (a-0.015)\mu_0(C)+2\epsilon .
\]
This joint estimate avoids division by a possibly tiny empirical probability.

For a nonempty proper increasing full family $\mathcal U$ let $u=|\mathcal U|/N$. Slice first at each fixed top pattern and apply~\eqref{maskgap} to the four core families. If at least one slice is proper and nonempty, its slack is at least $0.026(4/N)-0.001/N=0.103/N$ by the preceding proof. Averaging the four bounds gives at most $u-0.103/(4N)$ under the empirical core law with independent fair top bits. Passing to the actual law costs at most $2(N/4)\epsilon$ by the table applied at each fixed core mask, with no cost for empty or full top events. If every core slice is empty or full, the same proper nonempty top event occurs at every core mask, so we gain $0.015$ before the same error. In both cases
\begin{equation}\label{fullgap}
 \mu(\mathcal U)\le u-0.02/N .
\end{equation}
\end{proof}

\subsection{Heavy labels and losses}
\begin{lemma}[Heavy labels]\label{lem:heavy9}
Put $J_*=\log(2mn)/\log y$ and call a label $v$ heavy if $W(v)=\sum_{y<p\le y^2,\ p\mid v}1/p$ exceeds $T=0.003/(DN^2)$. In every pool the fraction $\beta$ of heavy labels is at most $0.001/N$. All heavy labels can be placed first, on distinct sites of full permission in their own pools, and these sites form an independent set.
\end{lemma}
\begin{proof}
Write $J_*=\log(2mn)/\log y\le7(D+2)\le8D$. This bounds the number of distinct prime divisors above $y$ of any label. Call a label $v$ heavy when
\[
 W(v)=\sum_{\substack{y<p\le y^2\\p\mid v}}1/p>T,\qquad
 T=\frac{0.003}{DN^2}.
\]
We show that the heavy fraction $\beta$ in each pool is at most $0.001/N$. For this purpose put
\[
 A=DN^2/y\le1/(2\cdot39^2) .
\]
Then $A<0.00033$, so $3/y<T/2$. For a heavy label the sum of $1/(p_1p_2p_3p_4)$ over ordered distinct quadruples from its sum exceeds $(T/2)^4$, since at each choice at most $3/y$ has been excluded. A product $P=p_1p_2p_3p_4$ may exceed $H$. Its divisibility frequency is at most $1/P+1/H$ by the progression step. Retaining the weight $1/P$ on the rounding error gives
\[
 \beta(T/2)^4\le
 \left(\sum_{p>y}p^{-2}\right)^4+
 \frac1H\left(\sum_{y<p\le y^2}p^{-1}\right)^4
 \le 2(12/(xy))^4 .
\]
Indeed on $(t,2t]$ for $t\ge y$ the reciprocal sum is at most
$\log2/\log t+1.5/\log^2 t<6/x$. Summing $6/(2^jyx)$ over $j\ge0$ bounds the first sum. The second is below one and $H>(xy)^4$. Thus
\[
 \beta N\le2N(8000A/x)^4\le
 \frac{2(8000/3042)^4}{39x^{5/2}}<0.001 .
\]

Place all heavy labels in all pools first, arbitrarily on distinct sites with full permission in their own pool. Equation~\eqref{permit} gives enough sites. These sites form a global independent set because the full mask is nonempty and adjacent permissions are disjoint.
\end{proof}

\begin{lemma}[Losses in the completion]\label{lem:loss}
Process the residual pools successively, testing each label against all assigned neighbours, including heavy labels in later pools. Then every residual label is forbidden at fewer than $\delta h$ sites by primes above $y$, where $\delta=0.005/N^2$, and every residual site is compatible with more than $\delta h$ residual labels of empty mask.
\end{lemma}
\begin{proof}
Process the residual pools successively. Test against all assigned neighbours, including heavy labels in later pools. Keep the original denominator $h$. For any remaining label the fraction of sites lost to primes above $y$ is at most
\[
 E/H+D\{T+J_*(y^{-2}+H^{-1})\}<\delta,\qquad
 \delta=0.005/N^2 .
\]
Indeed the multiplicity bound of Lemma~\ref{lem:pools} bounds each prime's contribution per direction by $1/p+1/H$, even for partially filled targets. The tail after multiplication by $N^2$ costs at most $16A^2<0.001$, and $N^2E/H<0.001$.

For the site estimate put $z=y^2/x^4>y$, $v=z^{0.475}$. On $(32,v]$ repeat the avoidance calculation with endpoints $v^{2^{-j}}$ truncated at 32 and degrees $a_j=2+2\lfloor(j+1)/3\rfloor$. Since $\log v>124$, the first two reciprocal sums are at most $\log2+0.75/31^2<0.695$, the others at most $\log2+0.75/\log^2 32<0.76$. Thus avoidance probabilities exceed $0.49,0.45$ respectively. The relative gaps sum to at most
\[
 \frac{2(0.695)^3}{0.49\cdot 3!}
 +3\sum_{i\ge0}\frac{0.76^{5+2i}}{0.45(5+2i)!}<0.243
\]
by a geometric bound with ratio $0.76^2/42$.

Let $U$ be the upper product on these intervals, $L$ its one-gap lower polynomial and $V$ the prime count in $(v,z]$ for a label. Then $L-VU$ minorizes avoidance throughout $(32,z]$. When $V\ge1$ it is nonpositive and otherwise it equals $L$. In the model $\mathbb E V\le\log(1/0.475)+1.5/124^2<0.745$. By independence the mean of the minorant exceeds $(1-0.243-0.745)\mathbb E U$. The common factor $\mathbb E U$ in both terms is essential. The model product for avoidance through $v$ gives
\[
 \mathbb E U\ge\frac{\log32}{\log v}
 \exp\left(-\frac{1.5}{\log^2 32}-\frac1{64}\right)>20/x .
\]
Here $\sum_{j\ge0}a_j2^{-j}=4+2\cdot2^{-2}/((1-1/2)(1-2^{-3}))=36/7$. Thus every divisor in the minorant is bounded by
\[
 \max\{v^{36/7+1},zv^{36/7}\}=z^{241/70}.
\]
With at most $x$ intervals the transfer error is at most
\[
 (x+2)z^{241/70}/H
 \le (x+2)x^{-482/35}e^{26-4x/245}<0.01/x .
\]
Thus more than $0.23h/x$ labels survive. They have empty mask. Primes above $z$ from assigned neighbours cost at most $DJ_*(1/z+1/H)\le4/x^2<0.01/x$. Even after preplacement more than $\delta h$ choices remain at each site, since $\beta+\delta\le0.006/N\le0.072/x$. All exponential comparisons here follow at $x=1024$ and decrease after clearing polynomial denominators.
\end{proof}

\subsection{The Hall step and the proof of \texorpdfstring{Theorem~\ref{bip}(a),(b)}{Theorem 1.4(a),(b)}}\label{sec:hall}
\begin{lemma}[Hall step]\label{lem:hall}
Consider one pool of size $h$, with permissions whose adjacent values are disjoint. Let $\mu$ be the empirical mask law of the original pool and $\pi$ the permission law of its sites. Call a residual label compatible with a residual site if its mask is contained in the site's permission and it shares no prime above $y$ with the label of any assigned neighbour. Suppose that:
\begin{enumerate}
\item[(a)] a set of labels of fraction at most $\beta$ has already been placed on sites of full permission, and these sites are removed from the residual sites, so that each permission class loses at most $\beta h$ sites;
\item[(b)] each residual label is incompatible, by primes above $y$, with fewer than $\delta h$ residual sites;
\item[(c)] each residual site is compatible with more than $\delta h$ residual labels of empty mask;
\item[(d)] $\pi(\mathcal U)-\beta-l\delta>\mu(\mathcal U)$ for every nonempty proper family $\mathcal U$ of masks closed under supersets, where $l$ is its number of minimal elements.
\end{enumerate}
Then the residual labels can be matched to the residual sites through compatible pairs.
\end{lemma}
\begin{proof}
We verify Hall's condition for a set $\mathcal X$ of residual labels. If no label of $\mathcal X$ has empty mask, let $\mathcal U$ be the upward closure of their masks and choose one representative of each of its $l$ minimal elements. At least $(\pi(\mathcal U)-\beta)h$ residual sites have permission in $\mathcal U$, and each contains a minimal mask. Its representative is compatible there except at fewer than $\delta h$ sites. Hence $|N(\mathcal X)|\ge(\pi(\mathcal U)-\beta-l\delta)h>\mu(\mathcal U)h\ge|\mathcal X|$.

If $\mathcal X$ contains a label of empty mask, that label is compatible with all but fewer than $\delta h$ residual sites. If $|\mathcal X|$ is at most the number of residual sites minus $\delta h$, we are done. Otherwise fewer than $\delta h$ residual labels lie outside $\mathcal X$, so by~(c) every residual site has a compatible label in $\mathcal X$. Hall's theorem~\cite{Hall} gives the matching.
\end{proof}

\begin{proof}[Proof of Theorem~\ref{bip}(a),(b)]
Place the heavy labels by Lemma~\ref{lem:heavy9} and match the residual pools one at a time by Lemma~\ref{lem:hall}. Hypotheses~(b) and~(c) are Lemma~\ref{lem:loss}. For~(d), Lemma~\ref{lem:perm} gives $\pi(\mathcal U)\ge u-0.001/N$, and $l\le N$, $\beta\le0.001/N$ and $\delta=0.005/N^2$. Hence $\pi(\mathcal U)-\beta-l\delta\ge u-0.007/N>u-0.02/N\ge\mu(\mathcal U)$ by Lemma~\ref{lem:full}. The walk handles primes up to $32$, disjoint permissions handle the primes in $(32,y]$, and the later assignment on each edge checks all larger primes. The labeling respects the pools, so in case~(a) each row receives its prescribed block.
\end{proof}

\begin{proof}[Proof of Corollary~\ref{boxes}]
Choose a longest factor whose removal leaves only bipartite factors, and use its coordinate as time, adding the closing edge if it is a path. The product $F$ of the remaining factors is bipartite, of order $m\le n^{d-1}$, with $\Delta(F)+2\le2d$. For $x=\log n\ge1024$ we have $D=e^{x/7}/(2x^3)\ge e^{x/9}$, since $2x/63-\log(2x^3)$ is positive at $1024$ and increasing. The hypothesis $x\ge9\log(2d)$ gives $D\ge2d$, so $m\le n^D$ and $\Delta(F)+2\le D$. Apply Theorem~\ref{bip}(a) with the identity twist and delete the added edges. For the second criterion, let $n_0=(2d)^{39/10}(4\log(2d))^4$. For large $d$ we have $\log n_0\le4\log(2d)$, so $n_0^{10/39}/(\log n_0)^{40/39}\ge2d$, and $n^{10/39}/(\log n)^{40/39}$ increases with $n$. Apply Theorem~\ref{bip}(c) in the same way.
\end{proof}

\subsection{The exponent \texorpdfstring{$10/39$}{10/39}}\label{sec:asym}
We prove Theorem~\ref{bip}(c). Throughout this subsection $Q_0$ is a sufficiently large fixed integer, and $n$ is sufficiently large in terms of $Q_0$; every lemma below holds under these conditions, and none is claimed for small $n$. Lemma~\ref{lem:pools} is used with the cutoff $q=Q_0$, Lemma~\ref{lem:perm} with permission rounding $\epsilon_P=O(N/H)$, and Lemma~\ref{lem:hall} without change. The numerical implications in Lemmas~\ref{lem:coreasy} and~\ref{lem:charge} are checked by the supplementary script \texttt{Check\_Theorem9.py}. That script checks the comparisons, not the limits.

We now change the intervals and repeat the comparison with two constraints. First, every divisor in a transferred polynomial must fit below $y^{3.899}$, just short of the pool scale $y^{3.9}$. Second, for each fixed core pattern $C$, the upper cost of a nonconstant increasing top event of fair mass $a$, divided by $R_C$, must fall below $ba$, where $bR_C$ bounds the core mass from below in the model calculation. We call this normalized upper cost the \emph{charge}. Shortening a polynomial reduces its divisor size but can increase its charge. Both budgets depend on the same initial avoidances.
Take $y=n^{10/39}$, $D=y/x^{40/39}$, $c=0.45$, $w=y^c$. Take four top intervals in descending order with endpoints $y^a$ for $a=1,0.8,0.66,0.545,c$. Fix a sufficiently large constant walk cutoff $Q_0$. With $M_0=\prod_{3\le p\le Q_0}p$ in place of $M$, reset $E=4M_0+5$ and $H=\lfloor n/M_0\rfloor=\Theta(n)$, so $y^{3.899}=o(H)$. For core endpoints $w^{u_j}$ starting at $u_0=1$ use successive ratios
\[
 0.58,\ 0.58,\ 0.58,\ 0.62,\ 0.508,\ 0.508,\ldots
\]
truncating at $Q_0$. Thus $N=16\cdot2^k=\Theta(x^{\log2/\log(1/0.508)})$ and $N\log N=o(x^{40/39})$.
Use $r_j=2,4,6,\ldots$ each four times. For $v=0.508$, the infinite degree sum is
$3\sum_{j=0}^3u_j+u_4(5+2v^4/(1-v^4))/(1-v)<7.605$. Thus even a one-gap correction costs at most $8.605c<3.899$ in exponent to base $y$. As in Lemma~\ref{lem:core}, distinct squarefree divisors within each product cost at most $1/H$ each. There are $O(k+1)$ products per pattern, including the bounded number of top pieces below. Thus the transfer error $O((k+1)y^{3.899}/H)$ remains $o(1/N)$ after summation over any fixed power of $N$. Impossible hits in empty intervals have zero mass throughout.

\begin{lemma}[Core estimates]\label{lem:coreasy}
Let $Q_0$ be sufficiently large and $n$ sufficiently large in terms of $Q_0$. For a core pattern $C$ with $m'$ avoidances among indices $0,\dots,3$, the one-gap lower polynomial has model mean at least $bR_C$ with $b=0.955-0.036m'+0.013\cdot\mathbf 1\{\text{index 3 avoided}\}$. Exposing core bits from the smallest primes upwards, for every preceding pattern the joint mass with a hit at the next bit is at most $0.499$ times the preceding mass, up to an additive error $O((k+1)y^{3.899}/H)$.
\end{lemma}
\begin{proof}
For $j<3$ the reciprocal sums tend to $s=-\log0.58$, and for $j=3$ to $-\log0.62$. At limit $a$ the avoidance and hit upper means tend to $A(a)=1-a+a^2/2$ and $B(a)=1-A(a)+a^3/6$. Indeed $\mathbb E\binom{v_j}{i}\to a^i/i!$ for fixed $i$, since terms with a repeated prime contribute $o(1)$ in the power sum. The next omitted terms therefore give the limiting ratios
\[
 \frac{a^3}{6A(a)}\quad\text{and}\quad \frac{a^4}{24B(a)}
 \qquad\text{(avoidance and hit, respectively)}.
\]
Hence the gap ratios $\mathbb E G_j/\mathbb E U_j$ are below $(0.045,0.009)$ for $j<3$ and $(0.029,0.006)$ for $j=3$, in avoidance, hit order. Later sums are below $0.678$ and avoidance probabilities above $0.507$ by Mertens for large $Q_0$. As before the remaining ratios sum to at most
$4(0.678)^5/(120\cdot0.507(1-0.678^2/42))<0.010$.
Thus for $m'$ avoidances among indices zero through three the lower mean is at least $bR_C$ with
$b=0.955-0.036m'+0.013\,{\bf1}_{\{3\text{ avoided}\}}$.

Here $0.955$ allows three hit gaps of $0.009$, one of $0.006$ and a tail of $0.012$. Changing a hit to an avoidance costs $0.036$ except at index three, where it costs $0.023$.

Expose core bits from smallest primes upwards. For any preceding pattern the joint mass with a hit at the next bit is at most $0.499$ times the preceding mass up to the stated additive error. Indeed multiply its upper product by the hit upper polynomial and compare with its one-gap lower mean. For indices below three the ratio is at most $0.424/(1-0.090-0.029-0.012)$, at three at most $0.387/0.988$, and later at most $(0.493+0.678^6/720)/0.990$ by the hit gap of degree at least six.
\end{proof}

\begin{lemma}[Charging top events]\label{lem:charge}
Let $Q_0$ be sufficiently large and $n$ sufficiently large in terms of $Q_0$. If $m'\ge3$ and indices $1$ and $2$ are avoided, raise the truncation degree $r_2$ to $4$ in both the upper and the lower polynomial, let $R_C$ be the model mean of the resulting upper product, and increase the value of $b$ in Lemma~\ref{lem:coreasy} by $0.044$. With these conventions the lower mean of the core polynomial is still at least $bR_C$, and $b\ge0.86$ in all cases. For every core pattern $C$ and every nonconstant increasing event $L$ on the four top bits, of fair mass $a$, the upper polynomial for the pair $(C,L)$ has model mean at most $(b-0.001)aR_C$, and every divisor in it is at most $y^{3.899}$.
\end{lemma}
\begin{proof}
For this comparison only, if $m'\ge3$ and indices 1 and 2 are avoided, raise $r_2$ to four in both bounds and redefine $R_C$ accordingly. The extra $2u_2$ is covered by the avoidance savings $u_1+u_2$. The raised gap ratio falls below $0.545^5/(120\cdot0.58)<0.001$, so increase $b$ by $0.044$. Now $b\ge0.86$.

Multiply each minimal pattern's prime counts by the core upper product. Shortening an early factor to $1$ or its prime count saves two degrees at mean ratio below $1.66$ or $1.288$ for avoidance or hit (four degrees and $1.725$ for the raised factor). For singleton counts the available exponent is at least
$3.899-c(7.605-\sum_{j<4:\,\mathrm{avoid}}u_j+2u_2{\bf1}_{\{r_2=4\}})$.
If bit zero is avoided, shorten factor one above $y^{0.92}$ when $m'=1$ and retain all factors when $m'\ge2$. If bit zero is hit, take $t=0.476,0.563,0.715,0.673$ for $m'=0,1,2,3$ respectively, within budget by substitution.

Keep factor zero through exponent $t$. For successive pieces ending at $t+d$ save $d$ with relative mean increase at most $e$ as follows.
\[
\begin{array}{c|rrrrrr}
d&0.10&0.17&0.23&0.28&0.33&0.36\\
e&0.009&0.031&0.068&0.116&0.188&0.246
\end{array}
\]
Split its count into $L,J$ below and above $y^{c-d/2}$ and use
$L-\binom L2+\binom L3+J(1-L+\binom L2)$.
The cubic covers a low hit and the nonnegative remaining term covers a high hit alone. Each monomial uses at most one high prime, giving exponent at most $3c-d$. For $\eta=-\log(1-d/(2c))$ the limiting ratio
$[B(s-\eta)+\eta A(s-\eta)]/B(s)$
is below the indicated $1+e$. For the rest use full shortening ($e=0.288$), with $d=1$ marking the final integration endpoint only. Put $a_0=t$, $a_i=\min(1,t+d_i)$. By Mertens the surcharge across all singletons relative to $R_C$ is at most $\sum_i e_i\log(a_i/a_{i-1})+o(1)$, below $0.092,0.060,0.016,0.024$, respectively. For example at $t=0.476$ the successive endpoints are
$0.476,0.576,0.646,0.706,0.756,0.806,0.836,1$.
The first term is $0.009\log(0.576/0.476)$ and the last is $0.288\log(1/0.836)$. The seven terms sum to less than $0.091868$. This is charged only once since the singleton intervals are disjoint. For bit zero avoided the surcharge is at most $0.288\log(1/0.92)+o(1)$, below $0.025$ if $m'=1$, zero otherwise.

Starting at zero shorten two factors for pairs (one if both avoided), four for triples (five if $m'=0$), three for four hits, dropping the largest top interval in this last case. For $m'=0$ the fifth bit is unrestricted. Its upper mean dominates the model probability, so the limiting shortening ratios for avoidance and hit are at most $1/0.508$ and $-\log(0.508)/0.492$, both below two. The respective exponents are bounded by $7.605c$ plus
\[
 1.8-2c(1+u_1),\quad
 2.46-2c\sum_{j=0}^3u_j-cu_3,\quad
 2.005-2c\sum_{j=0}^2u_j .
\]
Indeed $2u_4\ge u_3$ and shortening removes any raised degree in the last two cases. All totals are below $3.899$.

The first top reciprocal sum tends to $-\log(0.8)<0.224$, the others to values below $0.193$. Relative charges at ranks one through four are below $0.289,0.093,0.066,0.035$. A single specified interval costs at most $0.224\cdot1.288<0.289$, since the shortened factor is a hit. A pair costs at most $0.224\cdot0.193\cdot1.66\cdot1.288$ (only one shortening if both avoided). The four-hit charge is at most $0.193^3\cdot1.66^2\cdot1.725<0.035$. The triple charge is bounded by $0.224(0.193)^2\max(1.66^3\cdot1.725,2\cdot1.288^4)$. Without singletons these cost below $0.85a$ for fair mass $a$, since each rank $r\ge2$ charge is below $0.85\Pr(\operatorname{Bin}(4,1/2)\ge r)/\binom4r$. The fraction is the probability of visiting a given minimum on a uniform maximal chain stopped at an independent binomial rank. Visits are disjoint and imply membership at the uniform endpoint.

One singleton permits at most three other minima. One other minimum gives mass at least $9/16$ (equality for the complementary triple), and $0.289+0.093<0.859(9/16)$. Two or more others are pairs and give mass at least $11/16$. Two singletons allow one other minimum at most, costing in total below $0.224+0.193+0.092+0.093$ at mass at least $3/4$. Three cost below $0.224+2(0.193)+0.092$ at mass $7/8$. For four add the surcharge to $-\log c+o(1)<0.799$. For up to three singletons these bounds suffice since $b\ge0.86$. For four singletons we must keep the cases paired. The table uses the least available exponent and least $b$ within each row. The charge bound is $0.799$ plus the surcharge cap. The last column is $(b-0.001)15/16$.
\begin{center}\small
\begin{tabular}{@{}lrrrrrr@{}}
\toprule
Bit 0 & $m'$ & Available & $b$ & Cap & Charge & Target\\
\midrule
hit & 0 & 0.4767500 & 0.955 & 0.092 & 0.891 & 0.8943750\\
hit & 1 & 0.5645504 & 0.919 & 0.060 & 0.859 & 0.8606250\\
avoid & 1 & 0.9267500 & 0.919 & 0.025 & 0.824 & 0.8606250\\
hit & 2 & 0.7159304 & 0.883 & 0.016 & 0.815 & 0.8268750\\
avoid & 2 & 1.0145504 & 0.883 & 0     & 0.799 & 0.8268750\\
hit & 3 & 0.6741704 & 0.904 & 0.024 & 0.823 & 0.8465625\\
avoid & 3 & 1.0363700 & 0.860 & 0     & 0.799 & 0.8053125\\
avoid & 4 & 1.1241704 & 0.868 & 0     & 0.799 & 0.8128125\\
\bottomrule
\end{tabular}
\end{center}
For instance at $m'=3$ with bit zero hit, indices $1,2,3$ are avoided. Raising $r_2$ gives $b=0.955-3(0.036)+0.013+0.044=0.904$. Using $0.860$ from the other row with this surcharge would lose the inequality.
\end{proof}

\begin{lemma}[Gap for full families]\label{lem:gapasy}
Let $Q_0$ be sufficiently large. For all $n$ sufficiently large in terms of $Q_0$ and every nonconstant family $\mathcal U$ of full masks closed under supersets, with $u=|\mathcal U|/N$, we have $u-\mu(\mathcal U)\ge10^{-5}\min(u,1-u)$.
\end{lemma}
\begin{proof}
For a fixed core pattern $C$ and a \emph{nonconstant} increasing top event $L$ of fair mass $a$, the charge bound gives, up to the stated transfer errors,
\[
 \mu(C,L)\le(b-0.001)aR_C\le0.999a\mu_0(C).
\]
The empty and full slices have masses $0$ and $\mu_0(C)$ exactly. Replacing fair top bits by independent bits with parameter $0.49999$ costs at most $0.00004<0.001/16$, so this product law still majorizes every slice up to error.

Next replace the core bits in reverse exposure order. For a preceding pattern $P$, average over already replaced bits to obtain values $0\le h_0\le h_1\le1$ according to the current bit $I$. The contribution is
\[
 h_0\Pr(P)+(h_1-h_0)\Pr(P,I=1).
\]
Use the joint bound $0.499\Pr(P)$ plus error in the second term and increase $0.499$ to $0.49999$. Summing costs at most the sum of the errors, without dividing by $\Pr(P)$. For $p=0.49999$ the variance bound gives
$u-g(p)\ge(1-2p)\min(u,1-u)$ by splitting at $u=1/2$. Since $\min(u,1-u)\ge1/N$ for nonconstant events, after transfer
$u-\mu(\mathcal U)\ge10^{-5}\min(u,1-u)$.
\end{proof}

\begin{lemma}[Sparse placement]\label{lem:sparse}
Let $Q_0$ be sufficiently large and $n$ sufficiently large in terms of $Q_0$. Call a label \emph{heavy} if $\sum_{y<p\le y^2,\ p\mid v}1/p>T=4/y$, and \emph{many-factor} if it has more than $y^{0.86}$ distinct prime factors in $(y,y^2]$. All heavy and many-factor labels can be placed first, on sites of full permission, so that their fraction $\beta$ in each pool is $O(x^{-2})$ and every vertex has at most nine neighbours carrying many-factor labels. Afterwards primes above $y$ exclude each residual label from fewer than $\delta h$ sites, with $\delta=O(x^{-40/39})$.
\end{lemma}
\begin{proof}
Use $T=4/y$. The ordered pair version of the weight estimate bounds the heavy fraction by $O(((xy)^{-2}+H^{-1})/T^2)=O(x^{-2})$. Also preplace every many-factor label, that is, every label with more than $y^{0.86}$ prime factors in $(y,y^2]$. Their fraction is $O(y^{-1.62})$ by counting pairs, whose mean is $O(1+y^4/H)=O(y^{0.1})$.

In each pool allocate disjoint groups of $\lceil y^{1.5}\rceil$ full-permission sites, one group per many-factor label, possible since $Ny^{-0.12}=o(1)$. Choose one site independently and uniformly per group. The event that ten or more neighbors of a vertex are chosen has probability $O(D^{10}y^{-15})$ by a union bound (two choices in one group are impossible). It shares variables with at most $O(D^2y^{1.5})$ other events. Since $D^{12}y^{-13.5}=o(1)$, the symmetric Lov\'asz local lemma~\cite{EL} avoids all events, so every vertex has at most nine neighbours carrying many-factor labels. Place remaining heavy labels on unused full-permission sites. Thus $\beta=O(x^{-2})$. Since $J_*=\log(2mn)/\log y\le8D$, we may take $\delta=2[E/H+D\{T+J_*(y^{-2}+H^{-1})\}]=O(x^{-40/39})$ by the proof of Lemma~\ref{lem:loss}.
\end{proof}

\begin{lemma}[Site estimate]\label{lem:site}
Let $Q_0$ be sufficiently large and $n$ sufficiently large in terms of $Q_0$. Every residual site is compatible with more than $\delta h$ residual labels of empty mask.
\end{lemma}
\begin{proof}
At a residual site sift the original label pool only by $Q_0<p\le z=y^{1.9}$. The step $2M_0$ is a unit for every such prime. Each squarefree product $d$ of them selects one index class modulo $d$, giving $h/d+O(1)$ labels. Set the sieve density to zero at primes through $Q_0$. Mertens' formula gives the dimension-one product condition and $V(z)=\prod_{Q_0<p\le z}(1-1/p)\asymp1/x$. The lower linear sieve~\cite[Theorem 11.13]{FI} at level $z^s$, $s=2.04$, gives surviving fraction at least
\[
 \bigl(2e^\gamma\log(s-1)/s+o(1)\bigr)V(z)-O(z^s/H)\gg1/x,
\]
since $z^s=y^{3.876}$ and $H\asymp y^{3.9}$. The walk already handles primes through $Q_0$. Survivors have empty masks. Above $z$ the assigned neighbors cost at most
\[
 (Dy^{0.86}+9J_*)(1/z+1/H)+DJ_*(1/y^2+1/H)=o(1/x).
\]
As $\beta+\delta=o(1/x)$, more than $\delta h$ choices remain after preplacement.
\end{proof}

\begin{proof}[Proof of Theorem~\ref{bip}(c)]
Apply Lemma~\ref{lem:hall} with Lemmas~\ref{lem:sparse} and~\ref{lem:site} for hypotheses~(a)--(c). For~(d), the permissions satisfy $\pi(\mathcal U)\ge u-\epsilon_P$ with $\epsilon_P=O(N/H)$. Moreover $l\le N\min(u,(k+4)(1-u))$, since removing the least bit of each minimal mask gives a mask outside $\mathcal U$ with at most $k+4$ one-bit extensions. As $N(k+4)\delta=o(1)$, we have $l\delta=o(\min(u,1-u))$, and $\epsilon_P+\beta=O(N/H+x^{-2})=o(1/N)$, while $\min(u,1-u)\ge1/N$. Lemma~\ref{lem:gapasy} therefore gives~(d) for all sufficiently large $n$. The walk handles primes up to $Q_0$, disjoint permissions handle the primes in $(Q_0,y]$, and the later assignment on each edge checks all larger primes.
\end{proof}

\begin{remark}\label{rem:range}
Put $d_0=\log(1/0.508)$, $\alpha=\log 2/d_0$ and $\gamma=40/39-\alpha$. Since $0.002203<\gamma<0.002205$, for each fixed cutoff the Hall loss satisfies
\[
 N(k+4)\delta=O(x^{-\gamma}\log x).
\]
Any fixed additional power of $\log x$ still gives a quantity tending to zero. The practical limitation is the very slow decay.

To quantify this, consider the sufficient comparison $N(k+4)\delta<10^{-5}$ used with Lemma~\ref{lem:gapasy}. The upper estimate for label loss in Lemma~\ref{lem:sparse} includes the term $DT=4x^{-40/39}$. For $10^3\le Q_0\le10^{12}$ even
\[
 B:=16\cdot2^k(k+4)\cdot4x^{-40/39}<10^{-5}
\]
requires $t=\log x=\log\log n>9000$. Indeed, for $t\le8$ we have $B\ge256e^{-320/39}>10^{-5}$. For $t\ge8$ the logarithm of the endpoint after four core steps is $a x$, where $a=0.45(10/39)(0.58)^3(0.62)$. Since $\log((\log 10^{12})/a)<7.6$, this endpoint exceeds $Q_0$. Each further step multiplies its logarithm by $0.508$ until truncation, so $k\ge4+(t-7.6)/d_0$. Thus
\[
 \log B\ge f(t):=\log1024+\log\bigl(8+(t-7.6)/d_0\bigr)-7.6\alpha-\gamma t .
\]
The function $f$ is concave, with $f(8)>1.28$ and $f(9000)>-11.19>\log(10^{-5})$. This proves the claim throughout the interval, including jumps in $k$. The bound concerns this particular estimate, not the onset of odd primality. It gives no sufficient threshold for part~(c).
\end{remark}

\section{A necessary condition}\label{sec:lower}

\begin{proof}[Proof of Proposition~\ref{prop:biclique}]
Fix an odd prime labeling and let $\mathcal A,\mathcal B$ be the sets of labels on the two sides of the $K_{a,b}$. Every element of $\mathcal A$ is coprime to every element of $\mathcal B$. Put $Q=\fl{\sqrt N}$. Let $R_1$ be the set of odd primes $p\le Q$ dividing some element of $\mathcal A$, and $R_2$ the set of the remaining odd primes up to $Q$. No element of $\mathcal B$ is divisible by a prime of $R_1$, and by definition no element of $\mathcal A$ is divisible by a prime of $R_2$.

Write labels as $2j+1$ with $0\le j<N$. For an odd prime $p$ we have $p\mid 2j+1$ exactly when $j\equiv(p-1)/2\pmod p$. Thus the index set of $\mathcal A$ lies in an interval of $N$ consecutive integers and avoids one residue class modulo every $p\in R_2$. For each $q$ in $L(R_2)$ take $b_q=(q-1)/2$. For each index $j$ of $\mathcal A$, the Ramanujan sum $\sum_{1\le r\le q,\ (r,q)=1}e^{2\pi i r(j-b_q)/q}$ equals $\mu_{\rm M}(q)$, the M\"obius function, since $(j-b_q,q)=1$. Summing over $j$ and applying Cauchy--Schwarz shows that the squared moduli of the exponential sums of the index set over reduced fractions of denominator $q$ total at least $|\mathcal A|^2/\varphi(q)$. The fractions for $q\le Q$ are $Q^{-2}$-separated modulo one. The additive large sieve of Montgomery and Vaughan~\cite{MV} bounds the total by $(N+Q^2)|\mathcal A|$, giving
\[
 |\mathcal A|\le\frac{N+Q^2}{L(R_2)},\qquad
 L(R)=\sum_{\substack{q\le Q,\ q\text{ squarefree}\\ p\mid q\Rightarrow p\in R}}\frac1{\varphi(q)} ,
\]
and in the same way $|\mathcal B|\le(N+Q^2)/L(R_1)$. Every odd squarefree $q\le Q$ factors uniquely as $q_1q_2$ with all prime factors of $q_i$ in $R_i$, and $\varphi(q)=\varphi(q_1)\varphi(q_2)$. Since all terms are positive,
\[
 L(R_1)L(R_2)\ge\sum_{\substack{q\le Q\text{ odd}\\ q\text{ squarefree}}}\frac1{\varphi(q)}
 =\sum_{\substack{q\le Q\text{ odd}\\ q\text{ squarefree}}}\ \sum_{m:\ \mathrm{rad}(m)=q}\frac1m
 \ge\sum_{\substack{m\le Q\\ m\text{ odd}}}\frac1m\ge\frac12\log(Q+1)\ge\frac14\log N .
\]
Here $1/\varphi(q)=\prod_{p\mid q}(p^{-1}+p^{-2}+\cdots)$, every odd $m\le Q$ has an odd squarefree radical at most $Q$, and $1/m\ge\frac12\int_m^{m+2}dt/t$ for odd $m$. Since $N+Q^2\le2N$, we obtain $ab=|\mathcal A||\mathcal B|\le 4N^2/(\tfrac14\log N)$.
\end{proof}

\begin{proof}[Proof of Corollary~\ref{cor:biclique}]
The graph has order $N=2an$ and contains $K_{a,a}$. Proposition~\ref{prop:biclique} gives $a^2\le 64a^2n^2/\log(2an)$, that is $\log(2an)\le64n^2$.
\end{proof}

\begin{remark}\label{rem:lower}
(1) Complete bipartite graphs themselves are rarely odd prime. Youssef and Almoreed~\cite{YA} characterized the odd prime graphs $K_{m,n}$, in analogy with the theorem of Fu and Huang~\cite{FH} for prime labelings. In particular $K_{m,m}$ is not odd prime for $m=7$ and all $m\ge9$; the supplementary script confirms the relevant prime counts for $m\le10^6$. That obstruction is a single component of the graph joining labels with a common factor, and it disappears in products: by Theorem~\ref{bip}(a), $K_{a,a}\square C_n$ is odd prime whenever $\log n\ge1024$ and $a\le n^{1/7}/(2(\log n)^3)-2$.

(2) The order of magnitude in Proposition~\ref{prop:biclique} is known. Zhang and Li~\cite[Theorem 4.7]{ZL} prove that the coprimality graph of an interval of $N$ consecutive integers contains $K_{a,b}$ only if $ab\le CN^2/\log N$, and that $K_{a,b}$ with all labels $\equiv1\pmod 4$ exists when $a+b\le cN$ and $ab\le c^2N^2/\log N$; their Theorem~4.2 treats several cross-coprime classes. The bound can also be derived from the Hall--Halberstam--Richert mean-value estimate~\cite{Hall74,HR79}. The primes dividing elements of two cross-coprime sets $A,B\subseteq[1,X]$ form disjoint sets $S_1,S_2$, the count of integers composed of primes from $S_i$ is $\ll X\exp(-\sum_{p\le X,\,p\notin S_i}1/p)$, and every prime up to $X$ lies outside $S_1$ or outside $S_2$. Proposition~\ref{prop:biclique} contributes only an explicit constant, valid for all $N\ge2$, with a short proof for odd labels. The order $N^2/\log N$ cannot be improved for a single cross-coprime pair. Besides the construction of Zhang and Li, a direct example for odd labels is the following: the odd integers in $[3,2N]$ composed only of primes $\equiv1\pmod4$, and those in the same interval composed only of primes $\equiv3\pmod4$, are cross-coprime, and each set has order $N/\sqrt{\log N}$ by the Selberg--Delange method~\cite[Chapter~II.5]{Ten}. An improvement in the order of magnitude in Corollary~\ref{cor:biclique} therefore needs more structure than one pair, for instance the interaction of several layers of the product; improvements in the constant are not excluded. Berkove and Brilleslyper~\cite{BB} study complete bipartite subgraphs of coprimality graphs on consecutive integers, and Sárközy~\cite{Sarkozy} complete tripartite subgraphs of the coprime graph of large sets of integers. Related extremal problems concern sets without $k+1$ pairwise coprime integers~\cite{AK} and pairs of sets in which all cross pairs have a large common divisor~\cite{GW}.
\end{remark}

\section{A general matching criterion}\label{matching}
Fix a prime cutoff $Q\ge 3$. We say that a labeling is safe at a prime $p$ if no edge has both labels divisible by $p$.

Let $G$ have maximum degree at most $D\ge1$. Partition its moving vertices into independent classes $C$, each with a disjoint prescribed pool $L_C$ of $h_C=|C|$ distinct positive integers. Any fixed vertices carry distinct labels outside those pools and have no prime factor above $Q$. Suppose every assignment respecting the pools is safe at all primes at most $Q$. Fixed vertices can thus be ignored for larger primes.

For each class allow an exceptional set $E_C\subset C$ with $|E_C|\le e_C$. For $B\ne C$ let
\[
 r_{CB}=\max_{u\in B}|N_G(u)\cap(C\setminus E_C)|,\qquad
 a_B(p)=|\{x\in L_B:p\mid x\}|.
\]
This counts how many regular sites of $C$ one vertex in $B$ can exclude. Define a weight in $C$ by
\[
 W_C(v)=e_C+\sum_{B\ne C}r_{CB}\sum_{p\mid v,\ p>Q}a_B(p).
\]
For a possible set $T$ of at most $D$ labels on neighbours outside $C$, put
\[
 F_C(T)=\{v\in L_C:\text{some }u\in T\text{ and some prime }p>Q
                   \text{ satisfy }p\mid v,\ p\mid u\}.
\]
Choose an integer $U_C\ge\max_T|F_C(T)|$. We count in the original pool, including any labels already placed. Thus the same bound works at every stage. An upper weight for $v$ is a bound, uniform over permitted partial assignments in other classes, on the number of sites of $C$ forbidden to $v$ by assigned neighbours at primes above $Q$. A pointwise majorant of $W_C$ suffices.

\begin{theorem}[Heavy-label matching]\label{abstract}
Choose integers $0\le b_C<h_C$ satisfying
\[
 b_C+e_C+\sum_{B\ne C} r_{CB}b_B\le h_C.
\]
Suppose for every integer $1\le s\le\min(U_C,h_C-b_C)$ that
\begin{equation}\label{rank}
 |\{v\in L_C:W_C(v)>h_C-b_C-s\}|<b_C+s .
\end{equation}
Then there is a coprime labeling respecting every pool. Any valid upper weights in place of $W_C$ may be used consistently for ranking and for~\eqref{rank}.
\end{theorem}
\begin{proof}
In every class select its $b_C$ largest weights, with arbitrary tie breaking. Process classes in any order. Place only selected labels, avoiding exceptions and sites adjacent to previously selected sites. At most $e_C+\sum r_{CB}b_B$ sites are lost. The first inequality and independence inside each class ensure the selected sites together are independent.

Return to the classes in any order. Match remaining labels to remaining positions, forbidding large-prime conflicts with \emph{all} assigned neighbours, including first-pass sites in future classes. If Hall's condition fails, a set of $s$ labels misses more than $h_C-b_C-s$ remaining positions. At least one position misses all $s$, hence $s\le U_C$. Each of the $s$ labels is forbidden at all missed positions. For a factor $p$ of that label, at most $a_B(p)$ vertices of $B$ can carry a multiple of $p$, each affecting at most $r_{CB}$ regular sites. Thus each of the $s$ weights is strictly greater than $h_C-b_C-s$. The $b_C$ selected labels meet the same strict inequality, contradicting~\eqref{rank}. Hall's theorem~\cite{Hall} now completes the class. Every edge with a remaining endpoint is checked at its last assignment.
\end{proof}
\paragraph{A matching on nine vertices.}
Take $Q=3$ and four disjoint edges $c_i b_i$ ($1\le i\le4$), with an isolated vertex $b_5$. Use classes $C=\{c_i\}$ and $B=\{b_i\}$ and pools
\[
 L_C=\{7,1,5,11\},\qquad L_B=\{91,119,133,161,23\}.
\]
No label is divisible by 2 or 3. The only cross-pool common prime is 7. With no exceptions both incidence bounds are one and $U_C=1$. In $C$ the weights are $4,0,0,0$, so the unshifted test fails at $s=1$. Choose $b_C=1$, $b_B=0$. The first placement inequalities read $1\le4$ and $1\le5$. The shifted test for $C$ counts one weight above 2, fewer than two. In $B$, $U_B=4$ and the weights are $1,1,1,1,0$. Even at $s=4$ none exceeds $5-s=1$. Place 7 at $c_1$. In the second pass $b_1$ receives 23, and the other four labels of $B$ can be distributed arbitrarily. The three remaining labels of $C$ fit anywhere in that class. This example separates the two numerical tests without asserting that every successful algorithm must use preplacement.

\begin{corollary}[Progression form]\label{ap}
Let each pool be a progression of step coprime to every prime above $Q$. For an integer $H\ge1$ assume $h_C\ge H$, $e_C\le E$, $\sum_{B\ne C} r_{CB}\le R$ with $R\ge1$, and $h_B\le h_C+1$ whenever $r_{CB}>0$. Write
\[
 \wt(v)=\sum_{p\mid v,\ p>Q}(1/p+1/H).
\]
Let $0<\delta\le1$. Suppose every site has at least $\delta h_C$ compatible labels in its original pool against every admissible collection of at most $D$ neighbours. For $0<f<\delta$ it suffices that
\begin{align}
 (1+R)f+(Rf+E)/H&\le1,\label{first}\\
 |\{v\in L_C:\wt(v)>(1-t-E/H)/R\}|&<th_C
 \quad(f<t\le 1-\delta+f).\label{count}
\end{align}
\end{corollary}
\begin{proof}
Use $b_C=\fl{fh_C}$ and $U_C=\fl{(1-\delta)h_C}$. For $h=h_C$, each relevant target contributes at most $\ce{(h+1)/p}=\fl{h/p}+1$ multiples. Thus $E+Rh\wt(v)$ is an upper weight. Take $t=(b_C+s)/h$, which is strictly greater than $f$ even when $fh$ is nonintegral. Since $(Rf+E)/h\le(Rf+E)/H$, multiplying the first inequality with the smaller fraction by $h$ gives $b_C+e_C+\sum_{B\ne C}r_{CB}b_B\le fh+E+Rf(h+1)\le h$. For $s\le U_C$ we have $t\le1-\delta+f$. A value of $E+Rh\wt(v)$ greater than $h-b_C-s$ implies $\wt(v)>(1-t-E/H)/R$. Thus~\eqref{count} implies~\eqref{rank}.
\end{proof}

The sharper envelope $\max_{k\ge H}(\fl{k/p}+1)/k$ can replace $1/p+1/H$ in the weight. We use this refinement in Section~\ref{prismtest}.

\section{Residue classes for stacked prisms}\label{geometry}
For Theorem~\ref{main} we use $n$ path layers and cycles of length $k$. Here $N$ denotes a direction length, $H$ a pool size lower bound, and $U$ a fraction rather than the count $U_C$. Put
\[
 P=\max\{k,\lceil n/2\rceil\},\qquad 2kn\le4P^2.
\]
For $P\ge2730$ we apply Corollary~\ref{ap}. Below this cutoff one construction per width certifies every required height.

\begin{center}
\small
\begin{tabular}{@{}lll@{}}
\toprule
Range of $P$ & Cutoff $Q$ & Proof and verification files\\
\midrule
$[1,2730)$ & none & Block restriction, Section~\ref{rectangle}\\
&&\texttt{rectangle.cpp}, \texttt{witness.cpp}\\
$[2730,37530)$ & 5 & Progression scores, Section~\ref{finite}\\
&&\texttt{sieve.cpp}, \texttt{independent.cpp}\\
$[37530,2^{512})$ & Section~\ref{budgetsec} & Prime budget, 17 rows\\
&&\texttt{adaptive.py}, \texttt{check\_intervals.py}\\
&&\texttt{bridge.py}, \texttt{dual.py}\\
$[2^{512},\infty)$ & $\lfloor15B/32\rfloor$ & Analytic estimates, $B=\lfloor\log_2P\rfloor$\\
\bottomrule
\end{tabular}
\end{center}
The breaks reflect the estimates available for the shortest pool. At $P=2730$ the choice $M=15$ gives $H=180$, the first certified progression length. At $37530$ it would give $2500$, the upper endpoint of the last progression range. Here we change to $M=105$ and the prime budget. The final break makes $2^{B/16}\ge2^{32}$ in the analytic bound. These are sufficient cutoffs, with no claim of optimality.

Fix an integer $Q\ge5$, and let $M$ be the product of the odd primes at most $Q$. Suppose $P\ge2730$ and $H=\lfloor P/M\rfloor-2\ge100$. When working with a range of $P$ we may decrease $H$ to a common lower bound at least 100. All intervals of indices below are half-open integer intervals.
\begin{lemma}\label{geo}
There is an initial bijection to the required odd labels satisfying all coprimality tests at primes dividing $M$. Except for possibly fixed labels 1 and 3, the positions partition into independent classes. In a class of size $h\ge H$ the labels form a progression of step $2M$ or $4M$ in increasing order. Outside at most three positions of each class, all incidences to other moving positions are covered by at most four injections from subsets of the class, each into one class of size at most $h+1$.
\end{lemma}
Here \emph{all} incidences include those to classes processed later. This distinction is important for the initial assignments. We prove the lemma in the next three subsections. If $n\le2k$ we use the cycle construction with $N=k=P$. If $n>2k$ we use the path construction with $N=n$ and $P=\lceil n/2\rceil$. In either case $P\ge102M$.

\subsection{The two shifts}
Let $N$ denote the length used for the classes, either $k$ or $n$ as specified below. Choose $1\le d\le M$, $0\le s<M$ so that
\begin{equation}\label{units}
 1+s,\quad 1-N-s,\quad N+d,\quad N+d+s,\quad d-s
\end{equation}
are units modulo $M$. If $3\mid N$, require also that $1-s$ be a unit. Modulo three choose $(d,s)=(1,0),(0,1),(2,0)$ for $N\equiv0,1,2$ respectively. At each prime $p\ge5$ dividing $M$ choose $(0,2)$ if $N\equiv1\pmod p$. Otherwise choose $s=0$ and $d\in\{1,2\}$ avoiding $-N$. At three, the five entries of~\eqref{units}, reduced in order, are
$(1,1,1,1,1)$, $(2,2,1,2,2)$ and $(1,2,1,1,2)$ respectively. For $p\ge5$ and $N\equiv1$ the entries reduce to $(3,-2,1,3,-2)$. Otherwise they are $(1,1-N,N+d,N+d,d)$, all nonzero by choice. Whenever $3\mid N$, the extra entry $1-s$ is either 1 or $-1$ at each prime. Use the Chinese remainder theorem, representing zero for $d$ by $M$.

\subsection{Classes along the cycles}
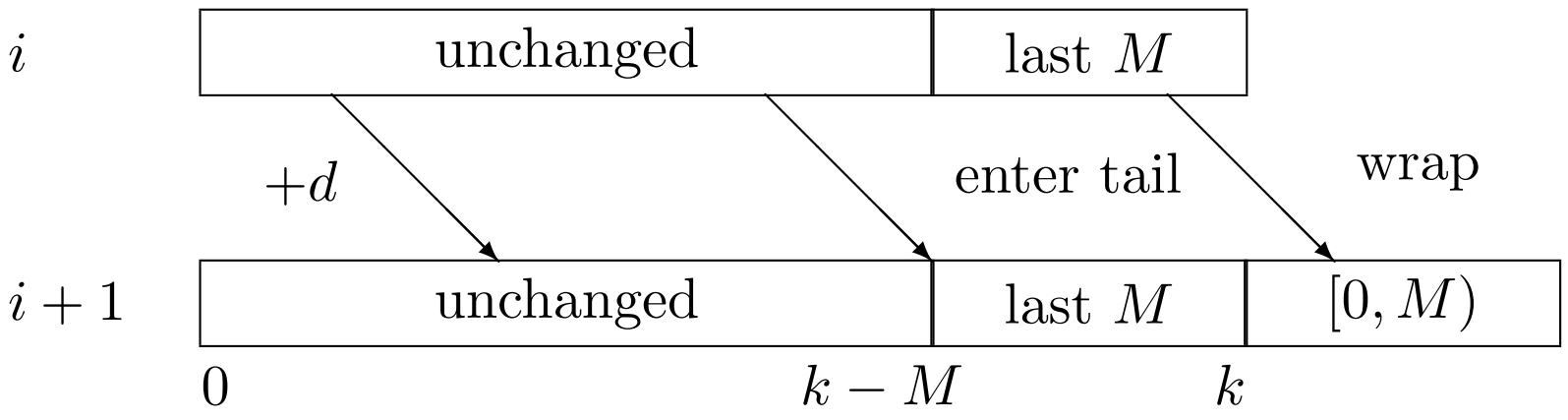
\begin{figure}[htbp]
\centering
\setlength{\unitlength}{1pt}
\begin{picture}(306,84)
\put(3,63){\makebox(30,14)[l]{$i$}}
\put(3,15){\makebox(30,14)[l]{$i+1$}}
\multiput(40,62)(0,-48){2}{\framebox(140,16){unchanged}\framebox(60,16){last $M$}}
\put(225,62){\vector(1,-1){32}}\put(240,14){\framebox(60,16){$[0,M)$}}
\put(255,42){\makebox(36,10){wrap}}
\put(65,62){\vector(1,-1){32}}\put(148,62){\vector(1,-1){32}}
\put(44,40){\makebox(30,10){$+d$}}
\put(175,42){\makebox(62,10){enter tail}}
\put(40,0){\makebox(200,12){$0$\hfill $k-M$\hspace{48pt}$k$}}
\end{picture}
\caption{Cycle construction in the unrotated coordinate $x$. A vertical edge advances by $d$ modulo $k$. The tail adds $s$ modulo $M$ on entry and loses $s$ on wrap. The extra box repeats the start of the lower row to show wrap. See also the edge table below.}\label{figcycle}
\end{figure}

Use $N=k$ (Figure~\ref{figcycle}). In layer $i$, $0\le i<n$, at cyclic position $j$ put $x=(j+id)\bmod k$. Let $\rho$ fix $[0,k-M)$ and rotate the last $M$ positions forward by $s$ within their interval. Explicitly $\rho(k-M+y)=k-M+((y+s)\bmod M)$ for $0\le y<M$. Place $1+2(ik+\rho(x))$. This permutes each layer's block. Around the cycle the index increments modulo $M$ are $1,1+s,1-k-s$. From one layer to the next, $x$ advances by $d$. The index increment is $k+d$ if the interval is unchanged, $k+d+s$ on entering the final interval without wrap, and $d-s$ on wrap. Thus~\eqref{units} gives the small-prime checks.

Take classes within each layer by $\rho(x)\bmod M$. They have sizes $\lfloor k/M\rfloor$ or $\lceil k/M\rceil$, and adjacent cycle positions lie in distinct classes. Exclude $x\in[0,M)\cup[k-2M,k)$, at most three points per class because $\rho$ permutes the last $M$ positions. At all remaining points the cycle neighbours have offsets $x\pm1$, and the layer neighbours, when present, have offsets $x\pm d$ with no rotation or wrap. Each direction gives one injection as asserted.

\subsection{Classes along the path}
Use $N=n$, $r=n\bmod3$ and $L=n-r$. Choose
\[
 \lfloor n/2\rfloor\le a<\lfloor n/2\rfloor+M,\quad a\equiv0\pmod3
\]
making $6n+4a\pm1$ and $2n+4r+4a\pm1$ units modulo $M$. At three this follows from $n\equiv r$. At every larger prime at most four residues are excluded. Use the Chinese remainder theorem.

\begin{figure}[htbp]
\centering
\setlength{\unitlength}{1pt}
\begin{picture}(288,83)
\put(0,34){\framebox(39,16){tip}}
\put(39,42){\line(1,1){24}}\put(39,42){\line(1,-1){24}}
\put(63,58){\framebox(48,16){$(0,0)$}}
\put(63,10){\framebox(48,16){$(0,2)$}}
\put(141,58){\framebox(48,16){$(1,0)$}}
\put(141,10){\framebox(48,16){$(1,2)$}}
\put(219,58){\framebox(48,16){$(2,0)$}}
\put(219,10){\framebox(48,16){$(2,2)$}}
\multiput(111,66)(78,0){2}{\vector(1,0){30}}
\multiput(141,18)(78,0){2}{\vector(-1,0){30}}
\put(243,58){\vector(0,-1){32}}
\put(78,35){\makebox(135,14){shared offsets $x_0,x_1,x_2$}}
\end{picture}
\caption{Path construction at a single layer for $k=7$. Each pair of boxes in one vertical column uses the same offset. For $k=6$ omit the tip and join the two leftmost body boxes directly. Successive path layers repeat this order with the next $u$.}\label{figpath}
\end{figure}
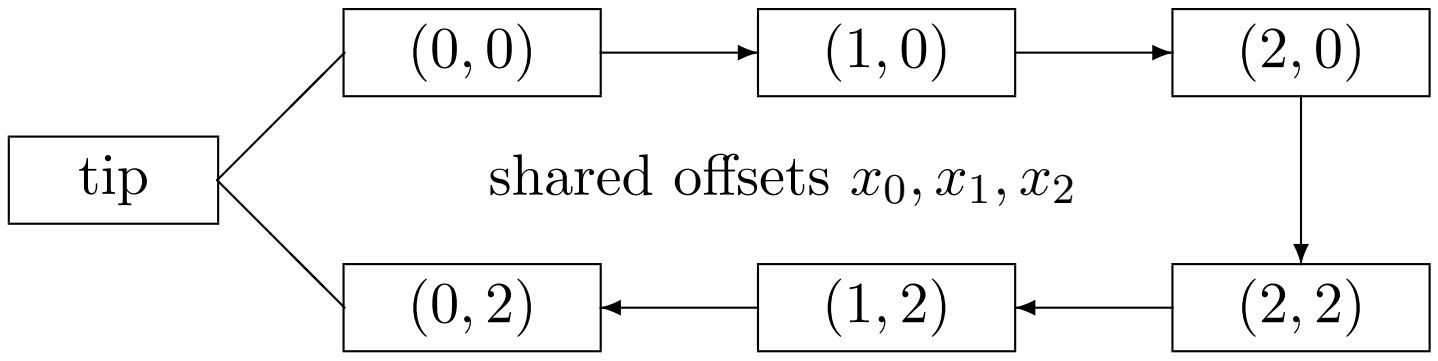

Order the layers along the path by $u=a,a+1,\ldots,n-1,0,\ldots,a-1$. This list is the physical path order, so $a-1$ and $a$ are the two endpoints. Since $P\ge102M$ and $r\le2$, we have $M<a<L$. Rotate the first $M$ positions backwards by $s$:
\[
 g(z)=\begin{cases}(z-s)\bmod M&z<M,\\z&z\ge M,\end{cases}
 \qquad x_q=g((u+qd)\bmod n).
\]
Let $m=\lfloor k/2\rfloor$. Around the cycle use columns as in Figure~\ref{figpath}, namely
\[
 (0,0),\ldots,(m-1,0),(m-1,2),\ldots,(0,2)
\]
and append a final column, called the tip, for odd $k$. Put $o=1$ for even $k$ and $o=2n+1$ for odd $k$. Place $o+4(nq+x_q)+\eta$ in column $(q,\eta)$. The two versions of each $q$ exhaust a block of $2n$ consecutive odd labels, leaving precisely the first $n$ odd labels for the tip when needed.

In each column offset increments modulo $M$ are $1,1+s,1-n-s$. Advancing $q$ gives index increment $n+d$ within one interval, $n+d+s$ on leaving the first interval without wrap, and $d-s$ on wrap. Reversing the order changes signs. At a turn the two facing labels differ by two. This checks the body at small primes.

\begin{center}
\small
\begin{tabular}{@{}lll@{}}
\toprule
Move & Reduced increment & Reason it is a unit\\
\midrule
Within a row or column & $1$ & consecutive offsets\\
Cross rotation boundary & $1+s$ & \eqref{units}\\
Close offset order & $1-N-s$ & \eqref{units}\\
Advance without crossing & $N+d$ & \eqref{units}\\
Enter tail or leave head & $N+d+s$ & \eqref{units}\\
Advance with wrap & $d-s$ & \eqref{units}\\
Turn between paired columns & $2$ (label difference) & $M$ odd\\
\bottomrule
\end{tabular}
\end{center}
In the first six rows the actual difference is the indicated increment times 2 in the cycle construction or 4 in the path body, up to sign modulo $M$. For instance, on wrap the advance $N+d$ loses $N$ from reduction and $s$ from rotation. Since $d\le M$, a single advance cannot skip the entire rotated interval.

For odd $k$ write $x=x_0$ and assign
\[
 t(x)=\begin{cases}
 2r+2a-1-2x&x<a,\\
 2n+2a-1-2x&a\le x<L,\\
 2n-1-2x&L\le x<n.
 \end{cases}
\]
The images (here listing inclusive label bounds) are the odd integers in $[2r+1,2r+2a-1]$, $[2r+2a+1,2n-1]$ and $[1,2r-1]$ respectively. Adding twice the tip to either facing body label gives one of the four units used to select $a$ on the first two pieces. The suffix is empty or uses 1 and possibly 3. Explicitly, for $\eta=0,2$ the sum $2t(x)+2n+1+4x+\eta$ is $2n+4r+4a-1+\eta$ on the first piece and $6n+4a-1+\eta$ on the second. For the label 3 the sums are $6n\pm1$. Only divisibility by 3 matters for this fixed label, and neither sum is divisible by 3.

Within pieces, tip differences are twice the absolute offset differences. The transition across $a$ is absent by the path order since $g$ fixes both $a-1$ and $a$. If $r>0$, the transition into the suffix has labels $2r+2a+1,2r-1$, coprime since the former is 2 modulo three when $r=2$. The wrap from $u=n-1$ to $u=0$ has one label 1 if $r>0$. If $r=0$, its signed difference in the reverse direction is $2(1+g(0))\equiv2(1-s)\pmod M$, a unit by the additional shift condition.

In each body column split its own offset $x_q$ at $a$, using $[0,a)$ and $[a,n)$. In the tip use $[0,a)$ and $[a,L)$ and fix the suffix. Within each interval take classes by offset modulo $M$. The slopes are $4$ and $-2$. Each interval has length at least $P-M-1$, so every class has size at least $H$. A class is confined to one column and one interval. Two adjacent sites there would have offsets equal modulo $M$ by the class definition, whereas the within-column increment is a unit modulo $M$. The same argument applies to the tip within either moving piece because its slope is $-2$. Edges between columns cannot have both endpoints in the same class.

In the current offset exclude
\[
 [0,2M),\qquad [a-M,a+M),\qquad[n-M,n).
\]
There are at most three excluded positions in any one class: the lower interval meets the first window and half the second, and the upper meets half the second and the last. At every other point the path directions change the offset by $\pm1$ within the same interval. Adjacent body columns change it by $0$ or $\pm d$ without rotation, wrap or interval change. Both body columns facing the tip use $x_0$. For directions within the body, source and target intervals have equal length. Counts in any two residue classes of an interval differ by at most one. For the tip, a separate observation is important: both facing columns have $q=0$, so the target offset is exactly the source offset, including its residue. The lower intervals agree. In the upper intervals the only discrepancy is $[L,n)$, containing at most two consecutive integers and hence at most one integer of the \emph{same} residue. There is no second rounding loss. The fixed suffix contributes no moving target. Each direction is injective because it is a path shift or a change of column at fixed layer. Thus its target class has size at most $h+1$ in both directions. In both constructions all labels in each moving pool are congruent modulo $M$. Thus every permutation within the pools preserves safety at every prime dividing $M$. This completes the proof of Lemma~\ref{geo}.

\section{The matching test for prisms}\label{prismtest}
We now specialize Corollary~\ref{ap} with the sharper weight.

Let $X>1$ be a strict upper bound for the labels. In the definitions below $p$ ranges over primes above $Q$, and $h$ ranges over integers. Define
\begin{equation}\label{weight}
 w_p=\max_{h\ge H}\frac{\lfloor h/p\rfloor+1}{h}
 =\max\left\{\frac{m+1}{H},\frac{m+2}{(m+1)p}\right\},\quad
 m=\lfloor H/p\rfloor,\qquad
 \wt(v)=\sum_{p\mid v,\ p>Q}w_p .
\end{equation}
Here $m$ is local to the prime $p$. The maximum is attained at $H$ or at the first multiple of $p$ above $H$, since the successive jump values decrease. In particular $w_p$ decreases weakly with $p$, and $w_p\le 1/p+1/H$.

Write $p_1,p_2,\ldots$ for these primes in increasing order. Let $j(T)$ be the largest $j$ with $\prod_{i=1}^j p_i\le T$, allowing zero. Let $U$ bound
\begin{equation}\label{row}
 \sup_{h\ge H}\frac1h\sum_{i=1}^{j(X^4)}\lceil h/p_i\rceil .
\end{equation}
It suffices to take the maximum for $H\le h<2H$, since every larger size splits into such sizes and ceilings are subadditive. Alternatively use $\sum_{i\le j(X^4)}(1/p_i+1/H)$.

\begin{lemma}\label{heavy}
Suppose $f>0$ satisfies
\[
 5f+(4f+3)/H<1,\qquad f+U<1-3/H.
\]
Suppose for every class of size $h$ and every $f<t\le f+U$ that
\begin{equation}\label{quantile}
 \#\{v\text{ in the class label set}:\ \wt(v)\ge (1-t-3/H)/4\}<th .
\end{equation}
Then the initial labeling can be completed by permuting labels within classes.
\end{lemma}

\begin{proof}
Each direction in Lemma~\ref{geo} contributes at most one to the multiplicity sum for its target class. In fact, for each target $B$ the maximum $r_{CB}$ is at most the number of injections into $B$. Thus $R=4$ and $E=3$ suffice. The fixed labels have no prime factor above $Q$. A site meets at most four labels, with product below $X^4$. Each distinct prime factor $p>Q$ of this product forbids at most $\ce{h/p}$ labels, since the step is coprime to $p$. Replacing the factors by the first $j(X^4)$ eligible primes bounds all losses by $Uh$. Apply Corollary~\ref{ap} with $\delta=1-U$ and weights~\eqref{weight}, using the sharper envelope immediately after the proof of that corollary. The weak threshold in~\eqref{quantile} bounds the strict one in~\eqref{count}.
\end{proof}

\section{The unrestricted tail}
Let $B=\lfloor\log_2 P\rfloor\ge512$, $X=2^{2B+4}$, $Q=\lfloor15B/32\rfloor$ and $f=7/100$. The prime product through an integer $m$ is at most $4^m$. For $m=2s+1\ge3$ the primes in $(s+1,m]$ divide the central binomial coefficient $\binom{2s+1}{s}\le 2^{2s}$ by symmetry. Induct using the bound at $s+1$, noting that an even $m>2$ adds no prime. Thus $M\le 2^{15B/16}$ and $H\ge2^{B/16}-3\ge2^{B/16-1}$.

Since $Q\ge240$, $j=j(X^4)\le(8B+16)/7$. Each block of 30 consecutive integers above $Q$ contains at most eight primes by reduction modulo 30. Grouping in eights and integrating the decreasing reciprocal gives
\[
 U\le \frac8Q+\frac8{30}\log(1+30j/(8Q))+\frac jH<0.67,
\]
where we use the alternative bound following~\eqref{row}. Indeed $1+30j/(8Q)<10.3$ by $Q\ge15B/32-1$, and $\log(10.3)<2.34$. For $a,b\ge0$ with $a+b>0$, the logarithmic derivative of $(aB+b)2^{-B/16}$ is at most $1/B-(\log2)/16<0$ for $B\ge512$. Thus the error bounds obtained using $1/H\le2^{1-B/16}$ decrease throughout this range.

The mean weight over any class is at most
\[
 \frac1Q+\frac{\log h}{h}+\frac{j(X)}h+\frac{j(X)}H<0.005 .
\]
To see this, use $w_p\le1/p+1/H$. For $p\le h$ use $h/p+1$ multiples in the $1/p$ term and sum $p^{-2}$ by integral comparison. Each factor $p>h$ contributes at most $1/h$ to that term. Finally $\log h\le \log X<2B+4$ and $j(X)\le(2B+4)/7$. A violation of~\eqref{quantile} would give mean at least $t(1-t-3/H)/4>0.015$ by concavity on $[0.07,0.74]$. Both size inequalities of Lemma~\ref{heavy} hold. This proves the theorem for this range.

\section{The intermediate range by a prime-factor budget}\label{budgetsec}
In a row $A\le P<B'$ of Table~\ref{ranges} put $X=4(B')^2$ and $H=\lfloor A/M\rfloor-2$. Use the finite maximum in~\eqref{row} for $H\le12000$ and the alternative bound for larger $H$.

\begin{table}[htbp]\centering\small
\caption{Parameters for the prime-factor estimate. The column $m$ counts the accepted intervals. The last two columns give $\lceil10^4(f+U)\rceil$ and a lower bound for $10^6$ times the minimum slack in the independent uniform-mesh check, rounded down.}\label{ranges}
\begin{tabular}{rrrrrrr}\toprule
$A$&$B'$&$Q$&$10^4 f$&$m$&End&Slack\\\midrule
37530&45000&7&1730&14&8556&1272\\
45000&60000&7&1720&10&8611&4011\\
60000&120000&7&1700&8&8578&6805\\
120000&300000&7&1700&6&8562&13946\\
300000&500000&7&1650&6&8524&14807\\
500000&1000000&11&1400&5&7847&18332\\
1000000&5000000&11&1400&5&7858&26191\\
5000000&$10^{8}$&11&1300&4&7851&24764\\
$10^{8}$&$10^{10}$&13&1000&3&7179&25398\\
$10^{10}$&$2^{38}$&17&800&3&6580&23157\\
$2^{38}$&$2^{50}$&23&700&2&6097&30947\\
$2^{50}$&$2^{70}$&29&700&2&6122&37710\\
$2^{70}$&$2^{100}$&41&700&2&5816&46448\\
$2^{100}$&$2^{150}$&61&700&2&5439&52510\\
$2^{150}$&$2^{220}$&89&700&2&5179&54265\\
$2^{220}$&$2^{320}$&137&700&2&4869&53677\\
$2^{320}$&$2^{512}$&211&700&2&4646&49380\\
\bottomrule\end{tabular}
\end{table}
\paragraph{The budget inequality.}
Let $[l,u]\subseteq[f,f+U]$ and suppose that~\eqref{quantile} fails at $t\in[l,u]$.

Take a fractional subset of total mass $th$ of the offending labels by taking at most one fractional label. For each $p>Q$ let $z_p$ be the mass of those selected divisible by $p$, divided by $h$. Then
\[
 0\le z_p\le w_p,\qquad
 \sum_p z_p\log_2 p\le u\log_2 X.
\]
The first inequality uses the progression property. The second follows by multiplying the distinct eligible prime factors of each label. For any $0<Y\le(1-u-3/H)/4$ every selected label has weight at least $Y$. Capping each individual contribution at $Y$ preserves this lower bound. Consequently
\begin{equation}\label{budget}
 l\le t\le\sum_p z_p\min(1,w_p/Y).
\end{equation}

\paragraph{Adaptive verification.}
Take $Y=(1-u-3/H)/4>0$. Write $c_i=\lfloor\log_2(p_i^{256})\rfloor$ and $C=u(1+\lfloor\log_2(X^{256})\rfloor)$. Then $\sum_i c_i z_{p_i}\le C$. Give the first 300 items capacities $w_{p_i}$, and merge all later items into one unlimited item with index 301. The cost per unit is $c_i$ and the value per unit is $\min(w_{p_i},Y)$. This replacement lowers costs and increases values weakly. The value per unit of cost is nonincreasing. Transferring expenditure to unused earlier capacity therefore shows that filling in index order, with an exact fractional last fill, maximizes the relaxed value $V$.

Accept the interval if $V<lY$, which contradicts~\eqref{budget}. Otherwise bisect at the midpoint and test both halves. Starting at $[f,f+U]$ in each row, the calculation terminates with the 78 accepted intervals counted in Table~\ref{ranges}. This procedure needs no monotonicity assumption about the count as a function of $t$. The program \texttt{adaptive.py} uses rational arithmetic and integer bit lengths, and records each endpoint and the positive difference $lY-V$. The independent program \texttt{check\_intervals.py} checks consecutive endpoints and recomputes each difference by the dual bound described below, with the exact capacities and 301 items. For the finite maximum defining $U$, only $H$ and the jumps $h\equiv1\bmod p_i$ need be tested.

\paragraph{Independent uniform-mesh check.}
As a cross-check, \texttt{bridge.py} covers the slightly larger range up to $\lceil10^4(f+U)\rceil/10^4$ in intervals of length $10^{-4}$. The same argument applies since these upper endpoints remain below $1-3/H$. Put $S=10^{10}$ and round $Y$ down to a multiple of $1/S$. In units of $1/S$ use capacities $a_i=\lceil Sw_{p_i}\rceil$, costs $c_i=\lfloor\log_2(p_i^{128})\rfloor$, budget $C=\lceil Su(1+\lfloor\log_2(X^{128})\rfloor)\rceil$ and values $v_i=\min(1,a_i/(SY))$. Item 201 now absorbs the tail. Rounding the last fractional fill up and the resulting normalized upper bound (total value divided by $S$) up to a multiple of $1/S$ preserves an upper bound on $t$. The slack is $l$ minus this bound.

For an independent upper bound, \texttt{dual.py} takes $\lambda=v_j/c_j$ at the marginal item $j$ and uses
\[
 t\le S^{-1}\left(\lambda C+\sum_{i=1}^{200}a_i\max(0,v_i-\lambda c_i)\right).
\]
For the adaptive calculation the same argument uses $S=1$, the exact capacities, values $\min(w_{p_i},Y)$ and the first 300 terms in the sum, bounding $tY$ instead of $t$. Indeed each unit earns at most its cost times $\lambda$ plus its positive excess, which vanishes for the unlimited item. Both checks verify the tabulated lower bounds over all $99\,014$ intervals.

\section{A finite progression certificate}\label{finite}
Use $Q=5$, $M=15$, $f=0.09$ and the same conventions for $H$ and $X$. The following finite statements are part of the computer-assisted proof.
\begin{center}\small
\begin{tabular}{rrrrrr}\toprule
$A$&$B'$&$H$&$X$&$j(X^4)$&$\lceil10^4(f+U)\rceil$\\\midrule
2730&3930&180&61779600&20&9016\\
3930&7530&260&226803600&21&8930\\
7530&18030&500&1300323600&22&8860\\
18030&37530&1200&5634003600&24&8911\\\bottomrule
\end{tabular}
\end{center}
The two size inequalities hold. It suffices to test $0.09<t\le0.905$. Use consecutive knots $b,c$ in the list
\[
 90,\ 120,\ 160,\ 220,\ 300,\ 420,\ 540,\ 650,\ 760,\ 840,\ 880,\ 905.
\]
For each odd integer $v\le X$, construct an upper weight $W(v)$ in millionths as follows:
\begin{enumerate}
\item For each prime $5<p\le2H$ dividing $v$, add $\lceil10^6 w_p\rceil$ once and divide out one copy of $p$.
\item Starting with the remaining integer, while it is at least $2H+1$, divide it by $2H+1$ rounding down and add $\lceil10^6/H\rceil$.
\end{enumerate}
If $b$ distinct primes above $2H$ remain, the residual integer is at least $(2H+1)^b$. Repeated division with flooring therefore makes at least $b$ iterations. Extra powers of smaller primes can only increase this count. For $p>2H$, formula~\eqref{weight} gives $w_p=\max(1/H,2/p)=1/H$. Hence $\wt(v)\le W(v)/10^6$.

For each pair of knots give each such integer the score
\[
 1000\,{\bf1}\left\{4W(v)/10^6+3/H\ge 1-c/1000\right\}-b.
\]
In every progression of odd integers of common difference 30 or 60 contained in $[1,X]$, every consecutive segment of length at least $H$ has strictly negative total score. This is the finite assertion checked by the programs below. It proves~\eqref{quantile} for $b/1000<t\le c/1000$ since fewer than $bh/1000$ labels meet even this relaxed threshold.

\paragraph{Direct verification.}
For each odd residue at each step, sieve one full progression starting at its least positive member. For prefix sums $F_j$ of scores, $F_0=0$, the necessary and sufficient test at endpoint $j\ge H$ is
\[
 F_j<\min_{0\le i\le j-H} F_i .
\]
Indeed every eligible segment ending at $j$ has score $F_j-F_i$ for some $0\le i\le j-H$, and the smallest such prefix gives the largest score.

The program \texttt{independent.cpp} performs this test separately for both steps in chunks of 32768 starting points with $2H$ additional terms when available. Every segment of length $H$ through $2H-1$ is tested. Every longer one splits into segments of these lengths. This implementation computes the weights by maximizing directly over $H\le h\le3H$, sufficient by~\eqref{weight}. All four ranges pass at both steps.

\paragraph{Second verification.}
The faster \texttt{sieve.cpp} sieves the 15 odd progressions of step 30 and splits alternate terms to obtain step 60. It rounds $3/H$ upwards in millionths. This can only add marked terms, hence only increase the score. The sieve chunk length $16384$ is even, so alternating indices have consistent parity across consecutive chunks. Group the scores into blocks of $w=\lfloor H/100\rfloor$ consecutive entries, allowing a partial last block. Any segment of length at least $H$ extends to a block segment of at least $\lceil H/w\rceil$ blocks by adding at most $2(w-1)$ entries. Each added score is at least $-b$. The same prefix-minimum test on block sums, with $2(w-1)b$ added to the maximum, is therefore sufficient. The largest corrected upper score over all tests is $-2100$. Odd integers are sieved by marking the unique residue of progression indices modulo each prime, which is invertible against the step. Both implementations use signed 64-bit integers for the large bounds and products where needed. No enumeration of entire prisms is needed in this range.

\section{The remaining rectangle}\label{rectangle}
For $P<2730$ we have $k\le2729$ and $n\le5458$. A labeling using in layer $r$, starting from zero, exactly the block
\[
 \{1+2(rk+v):0\le v<k\}
\]
restricts to an odd prime labeling on every initial sequence of layers. For $k=3$ take $v=(j+r)\bmod3$ at position $j$. Cycle gaps are one or two in indices and layer gaps are one or four. For $k=4$ use the same cyclic order $0,1,3,2$ in each layer, giving layer gap four. In both cases a common odd prime would divide a power of two.

\begin{proposition}\label{rect}
For each $5\le k\le2729$ there is a block labeling of the indicated kind through 5460 layers satisfying all edge tests.
\end{proposition}
\begin{proof}[Computer-assisted proof]
For every width we provide one record in the file \texttt{params.txt}. The program \texttt{rectangle.cpp} reconstructs the layers. The following rules specify the reconstruction, including the order of all random draws. All array indices are zero based. The records in increasing width are four whitespace-separated integers $(k,0,d,s)$, where $1\le d\le\lfloor k/2\rfloor$ and $0\le s<d$. The second field is a reserved trial index. No convergence assumption is needed. Failure at any layer aborts the verification.

\paragraph{State and coordinates.}
Initialize an unsigned 32-bit word $w=k$ once per width. Each call to $\operatorname{draw}(m)$ performs the three updates in the order shown, truncating to 32 bits after each operation, and returns the resulting $w\bmod m$:
\[
 w\gets w\mathbin{\mathrm{xor}}(w\ll13),\quad
 w\gets w\mathbin{\mathrm{xor}}(w\gg17),\quad
 w\gets w\mathbin{\mathrm{xor}}(w\ll5).
\]
The shifts insert zeros. Keep this state across layers, passes and trials. Form the template by rotating the last $d$ entries of $(0,\ldots,k-1)$ left by $s$. In layer $r$ a candidate array $a$ represents labels $1+2(rk+a[x])$ in decoder coordinates. At $x$ the preceding layer uses its saved array at $(x-d)\bmod k$, since the physical-to-array shift grows by $d$ per layer. A site passes if both cyclic edges and, for $r>0$, the preceding-layer edge have coprime endpoints.

\paragraph{Repair of a failed edge.}
At index $x$ distinguish a preceding-layer edge from a forward cyclic edge $(x,x+1)$, with cyclic indices reduced modulo $k$. For $t=0,\ldots,2k+49$ in order, use $i=x$, except that on a cyclic failure and odd $t$ use $i=x+1$. Choose
\[
 j=\begin{cases}
 \operatorname{draw}(k),&t<50,\\
 \lfloor(t-50)/2\rfloor,&t\ge50 .
 \end{cases}
\]
Skip $i=j$. For $t<50$ also skip if $a[i]\not\equiv a[j]\pmod3$. A skipped random attempt still consumes its draw. Swap the two entries. Accept immediately if both sites pass all incident tests described above. Otherwise undo the swap and continue. Exhaustion signals a failed repair.

\paragraph{Scan and restart.}
For each layer use at most 150 trials numbered from zero. Restore the template at the start of each trial. On a positive trial shuffle it by swapping $a[i]$ with $a[\operatorname{draw}(i+1)]$ for $i=k-1,\ldots,1$ in decreasing order. Make at most 40 passes per trial. In the certified run every layer succeeds in trial zero, so the reshuffle is never executed.
\begin{enumerate}
\item Scan $x=0,\ldots,k-1$. Check the preceding-layer edge first when present, then the forward cyclic edge with the current entries. Repair each failed test immediately.
\item On the first failed repair interrupt the scan. Starting with $b=x$, repeat three times: set $j=\operatorname{draw}(k)$, swap $a[b],a[j]$, and put $b=j$. Do this even on the last failed pass. Restart at zero if a pass remains, otherwise proceed to the next trial.
\item A full scan without a failed repair ends the search for that layer. Check the decoded labeling below and retain the array for the next layer.
\end{enumerate}
A successful swap rechecks every edge it can change in the current or preceding-layer tests. The separate final scan makes the correctness of a witness independent of this observation.

\paragraph{Verification in physical coordinates.}
The certificate criterion is independent of the search choices. For a decoded array $a$ at layer $r$, the physical labeling is
\[
 L_r(j)=1+2\big(rk+a[(j+rd)\bmod k]\big).
\]
The final loop reconstructs this array and verifies the following conditions at every layer:
\begin{enumerate}
\item The $k$ offsets are in $[0,k)$ and pairwise distinct.
\item For every $j$, $\gcd(L_r(j),L_r((j+1)\bmod k))=1$.
\item If $r>0$, for every $j$, $\gcd(L_r(j),L_{r-1}(j))=1$.
\end{enumerate}
For odd labels $v,u$ with $\delta=|v-u|/2$ we have $\gcd(v,u)=\gcd(v,\delta)$. Frequently occurring differences are checked by tabulating residues modulo $\delta$ divisible by any odd divisor greater than one of $\delta$. All other differences use a direct gcd. The check includes the closing edge and the transition from every preceding row. A second decoder, \texttt{witness.cpp}, stores the preceding physical row and tests odd prime factors of the full differences. For example, the record $(5,0,2,0)$ starts with the identity. The first two physical rows are $(1,3,5,7,9)$ and $(15,17,19,11,13)$. Both cyclic closures are coprime and the five vertical pairs are coprime. This illustrates the coordinate shift even without a repair.

Each decoder increments counters in its physical scan and checks them against the expected counts for each width and in total. The scans each check $20\,338\,909\,500$ cycle edges (including $14\,878\,500$ closing edges) and $20\,335\,184\,425$ edges between layers. Thus each run verifies $20\,338\,909\,500$ vertex placements and $40\,674\,093\,925$ edges, equal respectively to $5460\sum_{k=5}^{2729} k$ and $(2\cdot5460-1)\sum_{k=5}^{2729} k$.
\end{proof}

\begin{proof}[Proof of Theorem~\ref{main}]
Use Proposition~\ref{rect} and restriction for the finite rectangle, with the direct constructions at three and four. Theorem~\ref{thm:explicit} gives an independent proof when $kn\ge R_0$. For every other pair the appropriate estimate above verifies Lemma~\ref{heavy} for the classes of Lemma~\ref{geo}. The resulting labelings are bijective and every edge is coprime.
\end{proof}

\paragraph{Scope of the checks.}
The decoders share parameter records, generator, repair strategy and adjacency rule but check cycles in opposite directions. Agreement tests the computations conditional on the mathematical reductions above.
\section{Concluding remarks}\label{sec:conclusion}
Every stacked prism is odd prime. The proof uses finite certificates, whereas the dyadic constructions give explicit labelings at all orders in their range. For arbitrary products of paths and cycles our general threshold proves finiteness of the possible exceptions but is too large for enumeration. For $F\square C_n$ the biclique obstruction rules out unrestricted bipartite bases. It leaves a wide gap between the sufficient bounds and known failures.

These results leave four questions.

\begin{enumerate}
\item \emph{Small products.} Is every Cartesian product of finitely many paths and cycles odd prime? By Theorem~\ref{thm:explicit} only finitely many cases are in doubt, but they are far too many to check one by one. A natural test case is the ternary cube $Q_3^d=C_3^{\square d}$. Theorem~\ref{thm:explicit} covers it when $3^d\ge R_0$. For $d\ge2$ and $3^d<R_0$ none of our theorems applies. An explicit labeling for all $d$, comparable to the binary labeling of $Q_2^n$, would be of particular interest.
\item \emph{The degree bound.} Is the condition $\Delta(F)+2\le D$ in Theorem~\ref{bip} needed when the order bound $m\le n^D$ is kept? Our counterexamples have $m>e^{64n^2}/n$ and say nothing here.
\item \emph{The transition for $K_{a,a}\square C_n$.} For $D$ as in Theorem~\ref{bip}, the sufficient condition is $a\le D-2$. Corollary~\ref{cor:biclique} rules out $a>e^{64n^2}/(2n)$. We do not know whether the transition is polynomial or exponential in $n$.
\item \emph{A proof without certificates.} Is there a proof of Theorem~\ref{main} that needs no computer verification, for example by an explicit ordering of $C_k\square P_n$ that works for all $k$ and $n$?
\end{enumerate}

\section*{Data and code availability}
The complete supplement~\cite{zenodo} is available as \texttt{Zenodo35.zip} on Zenodo and as the identical \texttt{Checks\_V35.zip} with this paper. It contains the original prism certificates for Theorem~\ref{main}, \texttt{params.txt}, both numerical scripts for Sections~\ref{sec:explicit}--\ref{sec:lower} and their expected outputs. Appendix~A gives checksums and replay commands.

The authors used OpenAI's ChatGPT and Codex to help write and test the verification code. The programs run without AI. The authors checked the outputs against the certificates. Exact model versions were not recorded.

\noindent\textbf{Funding.} This research did not receive any specific grant from funding agencies in the public, commercial, or not-for-profit sectors.

\noindent\textbf{Competing interests.} The authors declare no competing interests.

\section*{Declaration of generative AI and AI-assisted technologies in the manuscript preparation process}
In 2026 the authors used ChatGPT and Codex to review prior work, develop proofs (including Sections~3--5) and draft the manuscript. Anthropic's Claude assisted with drafting Section~2 and revising the text. Claude and Muse assisted with critical review. The data and code statement describes AI assistance with programming. All six authors reviewed and edited the manuscript, checked the proofs and take full responsibility for the mathematics, code and final text.

\appendix
\section{Reproducing the finite verification}
Extract the supplement~\cite{zenodo}. The SHA-256 digests of \texttt{zenodo/Carter\_Fox\_Certificates\_v1\_1.zip} and \texttt{params.txt}, respectively, are
\begin{center}\small\ttfamily
02f8d8cdc9ac39a4d9f935f927f4701543b32a45efd0a68de1e205eb5f5c0a3d\\
ab2431f24ed86c556c05433ece687b9f571efbb7c603e4c6ce4d7a4d517eafbb

\end{center}
Extract the inner ZIP into a fresh directory. Use Python 3.10 or later with assertions enabled, GNU C++17, OpenMP and the undefined-behaviour sanitizer runtime. In that directory run
\begin{verbatim}
sha256sum -c SHA256SUMS
python3 verify.py --extra
python3 compare_tables.py /path/to/CarterFox_EJC_V35.tex
\end{verbatim}
Only the last command needs the manuscript. It compares 17 budget rows and four progression rows with \texttt{tables.txt}.

The driver checks the transcripts for 78 adaptive intervals, 99,014 mesh bins, eleven knot pairs per progression range and both rectangle decoders. The direct check scans both strides, up to $2\,817\,001\,800$ odd labels per stride. Both decoders verify Section~\ref{rectangle}'s counts. The second reports checksum $4023597351351669548$ modulo $2^{64}$ for identification. The edge tests establish coprimality.

One reference run (Linux, Python 3.12.16, GNU C++ 14.2.0, nine logical processors) returned \texttt{COMPLETE PASS} in 355 seconds. Runtime varies by machine.
\paragraph{Supplementary numerical checks for Sections~\ref{sec:explicit}--\ref{sec:lower}.}
Return to the outer directory and keep assertions enabled. Run \texttt{python3 Check\_Numerics.py} (requires \texttt{mpmath}) and compare with \texttt{expected.txt}. It checks the seven intervals through $10^8$, words through length $300$, Lemma~\ref{lem:tail} at $54.4$ and on $4560$ subintervals of $[54.4,100]$, Lemmas~\ref{lem:perm}--\ref{lem:loss} and Remarks~\ref{rem:range} and~\ref{rem:lower}(1).

Run \texttt{python3 Check\_Theorem9.py} (standard library only) and compare with \texttt{expected9.txt}. Rational logarithm bounds from the $\operatorname{arctanh}$ series with a geometric remainder certify the surcharge table and $32\cdot166=5312$ comparisons in Lemma~\ref{lem:charge}. The peak exponent bound is $3.89825$. This gives no threshold for Theorem~\ref{bip}(c).
\end{document}